\documentclass{article}
\usepackage[english]{babel}
\usepackage[T1]{fontenc}
\usepackage{charter} 
\usepackage{microtype}
\usepackage{amsmath,amsthm,amsfonts,amssymb,mathrsfs,tikz-cd}

\usepackage{enumitem}
\setlist[enumerate]{label={{\upshape(\alph*)}}}%
\usepackage[backend=bibtex, style=alphabetic]{biblatex}
\DeclareFieldFormat{postnote}{\mknormrange{#1}}
\DeclareFieldFormat{volcitepages}{\mknormrange{#1}}
\DeclareFieldFormat{multipostnote}{\mknormrange{#1}}
\usepackage[hidelinks]{hyperref}

\newcounter{relctr} %
\everydisplay\expandafter{\the\everydisplay\setcounter{relctr}{0}} %

\newcommand\labelrel[2]{%
	\begingroup
	\refstepcounter{relctr}%
	\stackrel{\textnormal{(\alph{relctr})}}{\mathstrut{#1}}%
	\originallabel{#2}%
	\endgroup
}
\AtBeginDocument{\let\originallabel\label} %

\def\<{\langle}
\def\>{\rangle}
\DeclareMathOperator\Ab{Ab}
\def\an{\mathrm{an}}
\def\alg{\mathrm{alg}}
\DeclareMathOperator\Alg{Alg}
\DeclareMathOperator\AR{AR}

\def\bA{\mathbf{A}}

\def\C{\mathbb{C}}
\def\cA{\mathcal{A}}
\DeclareMathOperator\CA{CA}

\DeclareMathOperator{\CAlg}{CAlg}
\DeclareMathOperator{\Cart}{Cart}
\def\cB{\mathcal{B}}
\def\cC{\mathcal{C}}
\def\cD{\mathcal{D}}
\def\cE{\mathcal{E}}
\def\cF{\mathcal{F}}

\def\cH{\mathcal{H}}
\DeclareMathOperator\Ch{Ch}

\def\cK{\mathcal{K}}
\DeclareMathOperator\cl{cl}

\DeclareMathOperator{\cofib}{cofib}

\DeclareMathOperator\colim{colim}
\DeclareMathOperator\CoSimp{CoSimp}

\DeclareMathOperator\Cris{Cris}
\def\cS{\mathcal{S}}

\def\dR{\mathrm{dR}}
\def\eft{\mathrm{eft}}
\DeclareMathOperator{\ev}{ev}

\DeclareMathOperator{\Diff}{Diff}
\DeclareMathOperator{\DF}{DF}
\def\DR{\mathrm{DR}}

\def\fm{\mathfrak{m}}
\DeclareMathOperator\Fil{Fil}

\DeclareMathOperator{\Fun}{Fun}

\DeclareMathOperator\gr{gr}

\DeclareMathOperator\Gro{Gro}
\DeclareMathOperator{\hatdR}{\widehat{\mathrm{dR}}}
\DeclareMathOperator\Hom{Hom}

\DeclareMathOperator\id{id}
\DeclareMathOperator\Id{Id}
\DeclareMathOperator\im{im}
\DeclareMathOperator\Inf{Inf}
\def\iso{\xrightarrow{\sim}}

\DeclareMathOperator\Mod{Mod}

\def\N{\mathbb{N}}

\def\op{\mathrm{op}}

\def\pr{\mathrm{pr}}

\DeclareMathOperator\ProCris{ProCris}

\DeclareMathOperator\PSh{PSh}
\def\Q{\mathbb{Q}}

\DeclareMathOperator\Set{Set}
\DeclareMathOperator\Sh{Sh}

\DeclareMathOperator\Spec{Spec}

\DeclareMathOperator{\st}{st}
\DeclareMathOperator{\Strat}{Strat}
\DeclareMathOperator{\StratAR}{StratAR}

\def\Z{\mathbb{Z}}
\DeclareMathOperator\Zar{Zar}
\newtheorem{thm}{Theorem}[subsection]

\newtheorem{lm}[thm]{Lemma}
\newtheorem{ft}[thm]{Fact}
\newtheorem{cor}[thm]{Corollary}
\theoremstyle{remark}
\newtheorem{rk}[thm]{Remark}
\theoremstyle{definition}
\newtheorem{df}[thm]{Definition}

\date{\today}
\title{Infinitesimal cohomology and singular cohomology}
\usepackage{authblk,orcidlink}
\author{Haohao \textsc{Liu}\thanks{\textbf{Mathematics Subject Classification} (2020): Primary 14F20; Secondary 14F40.}\,\orcidlink{0009-0007-5942-8174} \\ email \href{mailto:kyung@mail.ustc.edu.cn}{kyung@mail.ustc.edu.cn}}
\affil{College of Mathematics and Statistics, Center of Mathematics, Chongqing University, Chongqing, 401331, China}
\begin{document}\maketitle	\begin{abstract}
Grothendieck conjectures that for every  algebraic variety $X$ over $\C$, the singular cohomology $H^*(X^{\an},\C)$ is canonically isomorphic to the infinitesimal cohomology $H^*_{\inf}(X/\C)$, so that  infinitesimal cohomology provides a purely algebraic way to compute  singular cohomology, even for singular varieties. Hartshorne introduces the de Rham cohomology $H^*_{\DR}(X/\C)$, and shows that it is also isomorphic to $H^*(X^{\an},\C)$. We show a comparison isomorphism $H^*_{\inf}(X/\C)\iso H^*_{\DR}(X/\C)$. 
Combined with Hartshorne's theorem, it proves Grothendieck's conjecture. The definition of $H^*_{\DR}(X/\C)$ is extrinsic, and the isomorphism gives it an intrinsic interpretation. Moreover, we  prove the comparison isomorphism for not only the structure sheaf but also more general coefficients (crystals). We also study the comparison of the infinitesimal filtration with the Hodge filtration.
\end{abstract}
	\section{Introduction}\subsection{Singular cohomology, de Rham cohomology and Infinitesimal cohomology}For a complex algebraic variety $X$, let $X^{\an}$ be its complex analytification.
Let $H^*(X^{\an},\C)$  be its singular cohomology. Let $\Omega_{X/\C}^{\bullet}$ be the de Rham complex of algebraic differential forms on $X$. Its hypercohomology group $H^*_{\dR}(X/\C):=H^*(X,\Omega_{X/\C}^{\bullet})$ is called the \emph{algebraic de Rham cohomology} of $X$. Over a field of characteristic $0$, the algebraic de Rham cohomology is a Weil cohomology theory (see, e.g., \cite[\href{https://stacks.math.columbia.edu/tag/0FWC}{Tag 0FWC}]{stacks-project}). In characteristic $p>0$, it no longer has reasonable properties, roughly because of $d(x^p)=0$.
To construct a satisfactory $p$-adic cohomology, Grothendieck \cite{grothendieck68crystals} uses a ``topology'' for which locally means ``differentiably''. In characteristic $0$, this topology is known as the infinitesimal site, which provides an alternative to differential forms. Let $H^*_{\inf}(X/\C)$ be the infinitesimal cohomology of $X$ associated with the infinitesimal site $\Inf(X/\C)$.  Grothendieck (\cite[Theorem 1']{grothendieck1966rham} and \cite[Theorem 4.1]{grothendieck68crystals}) offers a purely \emph{algebraic} way to compute the singular cohomology. He shows that if $X$ is \emph{smooth}, then there are canonical isomorphisms $H^*_{\inf}(X/\C)\iso H^*_{\dR}(X/\C)\cong H^*(X^{\an},\C)$. Grothendieck \cite[Conjecture 4.2]{grothendieck68crystals} conjectures that even if $X$ is  singular,  $H_{\inf}^*(X/\C)\cong H^*(X^{\an},\C)$ still holds. Grothendieck's conjecture is proved by Deligne in an unpublished note called ``Cristaux discontinus''. We give another proof of Grothendieck's conjecture inspired by the strategy of \cite[V, Thm.~2.3.2]{berthelot2006cohomologie}. 
\begin{thm}[Theorem \ref{thm:Gro conj}]\label{thm:inf=Betti}
Let $X$ be a scheme locally of finite type over $\C$. Then there is a canonical isomorphism $H^*_{\inf}(X/\C)\cong H^*(X^{\an},\C)$.
\end{thm}For an embeddable $X$, i.e., if $X$ admits a closed immersion $X\hookrightarrow Y$ into a smooth variety $Y$ over $\C$, Hartshorne \cite{hartshorne75rham}  introduces another de Rham cohomology $H^*_{\DR}(X/\C)$. He shows that this group is independent of the choice of the embedding $X\hookrightarrow Y$, and establishes a comparison isomorphism  \begin{equation}\label{HDR=sing}H^*_{\DR}(X/\C)\cong H^*(X^{\an},\C).\end{equation} For a general $X$ which may not be embeddable, the theory sketched in \cite[Remark, p.28]{hartshorne75rham} is technically more difficult.   
We show that the infinitesimal cohomology is isomorphic to Hartshorne's de Rham cohomology for every algebraic variety $X$ over $\C$. Combined with \eqref{HDR=sing}, Theorem \ref{thm:Hinf=HDR} implies Theorem \ref{thm:inf=Betti}. If $i:X\to Y$ is $\Id_X$,  then  Theorem \ref{thm:Hinf=HDR} specializes to \cite[Thm.~4.1]{grothendieck68crystals}.
 \begin{thm}\label{thm:Hinf=HDR}Let $S$ be a locally Noetherian scheme over $\Q$.
Let $i:X\hookrightarrow Y$ be a closed immersion of schemes over $S$, with $Y$ smooth over $S$. Let $\hat{\Omega}_{Y/S}^{\bullet}$ be the formal completion of $\Omega_{Y/S}^{\bullet}$ along $X$.
Then for every $i\ge0$, there is a canonical isomorphism $H^i_{\inf}(X/S)\iso H^i(Y,\hat{\Omega}_{Y/S}^{\bullet})$.
 \end{thm}In Theorem \ref{thm:V232} \ref{inf=dR}, we show a comparison result for the infinitesimal cohomology with more general coefficients, namely  crystals. The special case for the structure crystal $O_{X/S}$ reduces to 
Theorem \ref{thm:Hinf=HDR}. \begin{rk}As a remarkable result,
Bhatt \cite[Cor.~4.27]{bhatt12completions} shows that the Hodge-completed derived de Rham cohomology is  isomorphic to Hartshorne's de Rham  cohomology. However, it is unclear what the nontrivial coefficients should be for the Hodge-completed derived de Rham cohomology theory. 
\end{rk} We also compare the natural infinitesimal filtration  on the infinitesimal cohomology group with the Hodge filtration on the de Rham cohomology group. If $X$ is smooth proper over $\C$, then the infinitesimal filtration $F^qH^i_{\inf}(X/\C)$ agrees with the Hodge filtration $F^qH^i(X^{\an},\C)$ (Corollary \ref{cor:inf fil Hodge fil}). For a singular proper complex variety $X$, the infinitesimal filtration is finer than the Hodge filtration (Remark \ref{inf fil vs Hdg fil} \ref{singular inf Hdg}). For every $p\ge0$, the $p$-th infinitesimal Chern class $c_p:K^0(X)\to H^{2p}_{\inf}(X/\C)$ has image in $F^pH^{2p}_{\inf}(X/\C)$, so the infinitesimal cohomology imposes more constrains on the Chern classes of singular varieties. 
 \subsection{Čech-Alexander complexes and inverse limits}
   In the setting of Theorem \ref{thm:Hinf=HDR}, Grothendieck introduces stratifications as linear counterparts of non-linear differential operators. He assigns a special sheaf, called a crystal,   to every stratified $O_Y$-module. Then he constructs a linearization functor $L$, which turns differential operators of $O_Y$-modules to linear morphisms of infinitesimal modules. 
      The de Rham complex $\Omega_{Y/S}^{\bullet}$ is a complex of differential operators of order $\le 1$. 
   By a kind of Poincaré lemma, the linearization $L(\Omega_{Y/S}^{\bullet})$ of the the de Rham complex is a resolution of the infinitesimal structure sheaf $O_{X/S}$. This gives rise to an isomorphism \[H^*_{\inf}(X/S)\iso H^*_{\inf}(X/S,L(\Omega_{Y/S}^{\bullet})).\] The Čech-Alexander technique computes cohomology in a topos. In this way,  Grothendieck computes   $H^*_{\inf}(X/S,L(\Omega_{Y/S}^{\bullet}))$ by unfolding the Čech-Alexander complex $\CA_Y^{\bullet}(L(\Omega_{Y/S}^{\bullet}))$ of the linearized complex $L(\Omega_{Y/S}^{\bullet})$. 

 The definition of  infinitesimal site  using nilpotent thickenings can be modified to define crystalline site   in characteristic $p>0$ (\cite[p.351]{grothendieck68crystals}). From this, Berthelot \cite{berthelot2006cohomologie}  establishes a $p$-adic Weil cohomology, known as the crystalline cohomology.   As \cite[p.11]{berthelot2006cohomologie} mentions, compared with the crystalline cohomology, the extra technicalities of infinitesimal cohomology arise from  inverse limits related to the nilpotence condition. 
  On the crystalline side, the Čech-Alexander complex $\CA_Y^{\bullet}$ is the evaluation at a particular object of the crystalline site $\Cris(X/S)$ (namely the divided power infinitesimal neighborhood of  infinite order $D_X(Y^{\bullet+1})$ \cite[I, Définition 4.1.7]{berthelot2006cohomologie}). On the infinitesimal side, however, the corresponding infinitesimal neighborhood of  infinite order $\Delta_X(Y)$ is a formal scheme but not a scheme. Although not an object of $\Inf(X/S)$, it is represented by a direct system $(\Delta_X^i(Y))_{i\ge0}$ in $\Inf(X/S)$ comprised of  infinitesimal neighborhoods of  finite order. For this reason,  the definition of  $\CA_Y^{\bullet}$ in infinitesimal cohomology contains an inverse limit. Similarly, the crystalline linearization functor is defined using the structure sheaf of $D_Y(Y\times_SY)$, while to define the infinitesimal linearization, Grothendieck replaces it with the limits of the inverse system of structure sheaves of $(\Delta^i_Y(Y\times_SY))_{i\ge0}$. 
  
   Several problems with the inverse limit  functor are that it is not right exact, and does not commute with tensor product. An inverse limit of quasi-coherent sheaves may not be quasi-coherent. Inverse limit of sheaves may not commute with pullback. \begin{rk}
  	Bhatt and de Jong \cite[Remark 3.7]{bhatt11crystalline} sketch another strategy to proving Theorem \ref{thm:Hinf=HDR},  without stratifications nor linearizations. For crystalline sites, they give a vanishing theorem \cite[Theorem 3.2]{bhatt11crystalline} for the crystalline   sheaf of differentials. This cohomological vanishing result reduces the crystalline version of Theorem \ref{thm:Hinf=HDR} to the affine case, which in turn is proved with a Čech-theoretic approach. An infinitesimal analog of the vanishing theorem for the infinitesimal  sheaf of differentials  is \cite[Proposition 7.9]{cortinas03rham} (see also \cite[Theorem 1.9]{cortinas07infinitesimal}). 	The strategy in \cite[Remark 3.7]{bhatt11crystalline} also counts on the Čech-Alexander technique, so carrying it out shall lead to similar technical problems with  inverse limits.
  \end{rk}
\subsection*{Notation}
For an abelian category $\cA$, let $\Ch^+(\cA)$ (resp. $\Ch^{\ge0}(\cA)$) be the category of bounded below cochain complexes (resp. complexes in non-negative degrees)  over $\cA$.
For a topological space $X$, let $\Ab(X)$ be the category of abelian sheaves on $X$.
Given a category $\cC$, let $\PSh(\cC)$ be the category of presheaves on $\cC$, i.e., functors $\cC^{\op}\to\Set$. For a site $\cS$, let $\Sh(\cS)$ be the category of sheaves on $\cS$. Let $e$ be the presheaf assigning the singleton $\{*\}$ to all objects of $\cS$. Then $e\in \Sh(\cS)$ and is a final object of $\PSh(\cS)$.  The global section functor $\Sh(\cS)\to \Set$ is $\Gamma(\Sh(\cS),\cdot):=\Hom_{\Sh(\cS)}(e,\cdot)$. 
For a ringed site $(\cC,O_{\cC})$, let $\Mod(O_{\cC})=\Mod(\cC,O_{\cC})$ be the category of $O_{\cC}$-modules on $\cC$.

For a morphism of schemes $Y\to S$ and $n\in \Z_{\ge0}$, let $P^n_{Y/S}$ be the sheaf of principal parts of order $n$. Let $P^{\infty}_{Y/S}:=\lim_nP^n_{Y/S}$. For an immersion of schemes $i:X\hookrightarrow Y$, let $\Delta_X^n(Y)$ be the $n$-th infinitesimal neighborhood of $X$ in $Y$. Let $P_X^n(Y)$ be the structure sheaf of the scheme $\Delta_X^n(Y)$.  
Let $P_X(Y):=\lim_{n\ge0}P_X^n(Y)$ be the completion of $O_Y$ along $X$ in the sense of \cite[Définition 10.8.2]{EGA1springer}, where each $P_X^n(Y)$ is a pseudo-discrete sheaf of rings. Then $P_X(Y)$ is an $i^{-1}O_Y$-algebra on $X$. By \cite[Proposition 10.6.3]{EGA1springer}, the topologically ringed space $(X,P_X(Y))$ is a formal scheme, denoted by $\Delta_X(Y)$.\begin{rk} From \cite[Proposition 10.8.3]{EGA1springer}, if $X\to Y$ is a closed immersion defined by an  ideal sheaf $I\subset O_Y$ of  finite type, then $\Delta_X(Y)$ is an adic formal scheme, which is called the \emph{formal completion} of $Y$ along $X$.\end{rk} 

\section{Infinitesimal sites and Stratifying sites}\subsection{Infinitesimal sites and infinitesimal topoi}
We recall the infinitesimal site, the infinitesimal topos, the structure sheaf, the infinitesimal ideal sheaf, etc.
We only emphasize differences compared with the crystalline cohomology theory. If a result for crystalline cohomology has an analog for infinitesimal cohomology and can be proved similarly, we use it directly. 

Fix two universes $\underline{U}$ and $\underline{V}$ with $\underline{U}\in\underline{V}$. Let $f:X\to S$ be a morphism of schemes. Grothendieck \cite[p.331]{grothendieck68crystals} introduces the  \emph{infinitesimal site} $\Inf(X/S)$. 
\begin{df}Define a site $\Inf(X/S)$ as follows. An object of it is a nilpotent thickening $U\to T$ over $S$, where $U$ is a Zariski open subset of $X$, and $T$ is an $S$-scheme belonging to $\underline{U}$. By a covering family $\{(U_i,T_i)\to (U,T)\}_{i\in I}$, we mean that for every $i\in I$, $T_i\to T$ is an open immersion,  and $T=\cup_{i\in I}T_i$. Then $\Inf(X/S)$ is a site, called the \emph{(small) infinitesimal site} of $f:X\to S$. Let $(X/S)_{\inf}$ be the corresponding topos, called the \emph{infinitesimal topos} of $X$ over $S$.\end{df}
From $\underline{U}\in\underline{V}$,  $\Inf(X/S)$ is a small site in $\underline{V}$. For a description of sheaves of sets on $\Inf(X/S)$, see \cite[III, 1.1.4]{berthelot2006cohomologie}. For a sheaf $E$ on $\Inf(X/S)$ and $(U,T)\in \Inf(X/S)$, let $E_T=E_{(U,T)}$ be the induced Zariski sheaf on $T$.\begin{rk}\label{rk:enoughpoint}The infinitesimal topos has enough points in the following sense. Let $P$ denote the punctual topos. For $(U,T)\in\Inf(X/S)$ and $t\in T$, the functor \[\xi_{T,t}^*:\Sh(\Inf (X/S))\to \Set,\quad E\mapsto E_{T,t}\] is the pullback functor of a morphism of topoi $\xi_{T,t}:P\to (X/S)_{\inf}$, called a point of $(X/S)_{\inf}$.
	From the proof of \cite[III, Proposition 2.1.10]{berthelot2006cohomologie}, the family of points 
	$(\xi_{T,t})$ (with $(U,T)\in\Inf(X/S)$ and $t\in T$) is conservative.\end{rk}  Let $O_{X/S}$ be the structure sheaf of rings on $\Inf(X/S)$. Then $((X/S)_{\inf},O_{X/S})$ is a ringed topos. Let \[u_{X/S}:(X/S)_{\inf}\to X_{\Zar}\] be the morphism of topoi  from \cite[III, Proposition 3.2.3]{berthelot2006cohomologie}, called the \emph{projection from the infinitesimal topos to the Zariski topos}. For every $(U,T)\in \Inf(X/S)$ and every Zariski sheaf $F\in \Sh(X)$, the inverse image $(u_{X/S}^*F)_{(U,T)}$ is $F|_U$ viewed as a sheaf on $T$.  Let \[i_{X/S}:X_{\Zar}\to (X/S)_{\inf}\] be the morphism of ringed topoi from \cite[III, Proposition 3.3.2]{berthelot2006cohomologie}, known as the \emph{immersion of the Zariski topos into the infinitesimal topos}. It satisfies $u_{X/S}\circ i_{X/S}=\Id_{X_{\Zar}}$. Let $J_{X/S}$ be the sheaf on $\Inf(X/S)$ defined in  \cite[III, 1.1.4]{berthelot2006cohomologie}. For every $(U,T)\in\Inf(X/S)$,  one has $J_{X/S,T}=\ker(O_T\to O_U)$. There is a canonical exact sequence\begin{equation*}0\to J_{X/S}\to O_{X/S}\to i_{X/S*}O_X\to0\end{equation*} 
of $O_{X/S}$-modules. 

\subsection{Stratifying sites and stratifying topoi}Let $S$ be a scheme, $g:X\to Y$ be a morphism of schemes over $S$. The stratifying site is a subsite of the infinitesimal site $\Inf(X/S)$, on which one can interpret a module on $Y$ fortified with a stratification as a sheaf with reasonable properties. \begin{df}\label{Strat site}Let $Y\Strat(X/S)$ be the full subcategory of $\Inf(X/S)$ of objects $U\to T$ such that there is a morphism $h:T\to Y$ over $S$ with $h|_U=g|_U$ as morphisms $U\to Y$. This subcategory inherits the induced topology of $\Inf(X/S)$, making $Y\Strat(X/S)$ a site, called the \emph{stratifying site}. Let $(X/S)_{Y\Strat}$ be the associated topos, known as the \emph{stratifying topos}.\end{df}  
If $g:X\to Y$ is $\Id_X$, then $Y\Strat(X/S)$ becomes $\Strat(X/S)$ introduced in \cite[p.332]{grothendieck68crystals}. For a general $g:X\to Y$, by \cite[III, Proposition 1.1.5]{berthelot2006cohomologie}, the restriction functor $\Sh(\Inf(X/S))\to \Sh(Y\Strat(X/S))$ commutes with $\underline{V}$-limits and $\underline{V}$-colimits. Then by \cite[IV, Corollaire 1.7]{SGA4-1}, it is the inverse image functor $j^{-1}$ for a morphism of topoi \begin{equation}\label{Strat to inf}j:(X/S)_{Y\Strat}\to (X/S)_{\inf}.\end{equation}From \cite[III, Proposition 1.2.3]{berthelot2006cohomologie}, \eqref{Strat to inf} is an equivalence of categories when $Y\to S$ is quasi-smooth. Whence, in the setting of Theorem \ref{thm:Hinf=HDR}, it makes no difference to consider the full infinitesimal topos or the stratifying topos. We still write $O_{X/S}$ for $j^{-1}O_{X/S}$. Then $((X/S)_{Y\Strat},O_{X/S})$ is a ringed topos. Let $u'_{X/S}$ be the composition \[(X/S)_{Y\Strat}\overset{j}{\to} (X/S)_{\inf}\overset{u_{X/S}}{\to}X_{\Zar}\] of morphisms of topoi. Then for every $E\in \Sh(Y\Strat(X/S))$ and every open subset $U$ of $X$, one has \begin{equation}\label{u'*}
	\Gamma(U,u'_{X/S*}E)=\Gamma((U/S)_{Y\Strat},E).
\end{equation}

\section{Linearizing differential operators and an ideal}
Given a morphism $X\to S$ of schemes, Grothendieck \cite[Sec.~6.4]{grothendieck68crystals} introduces the linearization functor, which turns a complex of sheaves on $X$ with differential operators to a complex of sheaves on the stratifying site $\Strat(X/S)$. He shows that the two complexes have isomorphic cohomology groups. Thus,  he expresses $H^*_{\dR}(X/S):=H^*(X,\Omega_{X/S}^{\bullet})$ as a cohomology on $\Inf(X/S)$ when $X\to S$ is \emph{smooth}. We extend Grothendieck's  functor slightly to the setting of Theorem \ref{thm:Hinf=HDR}. Furthermore, we introduce an ideal $K$ of the linearization $L(O_Y)$, which plays an important role in the infinitesimal interpretation of the Hodge filtration.

Let $Y\to S$ be a morphism of schemes.  Let $\Diff(Y/S)$ be the category of $O_Y$-modules, with morphisms being the differential operators of finite order  relative to $S$. Let $\Strat(O_Y)$ be a category, where objects are $O_Y$-modules equipped with a stratification relative to $S$, and morphisms are $O_Y$-linear and horizontal.
Let $\StratAR(O_Y)$ be the category of Artin-Rees $O_Y$-pro-modules fortified with a stratification relative to $S$, with  horizontal $O_Y$-linear morphisms. Grothendieck \cite[Sec.~6.3]{grothendieck68crystals} introduces the formalization functor \[Q^0:\Diff(Y/S)\to \StratAR(O_Y), \quad M\mapsto (P^n_{Y/S}\otimes_{O_Y}M)_{n\ge0}.\]
\subsection{Linearization functor}
Let $X\to Y$ be a morphism of schemes over a scheme $S$.  By \cite[\href{https://stacks.math.columbia.edu/tag/01AH}{Tag 01AH (1)}]{stacks-project}, the category $\Mod(Y\Strat(X/S),O_{X/S})$ has limits. For a category $\cC$, let $\AR\cC$ be the category of Artin-Rees pro-object of $\cC$ in the sense of \cite[p.345]{grothendieck68crystals}, except that we use $\N$ as the index set instead of $\Z$. 

\begin{df}\label{df crystal}An object $E\in \AR( \Mod(Y\Strat(X/S),O_{X/S}))$ is called an \emph{Artin-Rees pro-crystal} if for every morphism $g:(U',T')\to (U,T)$ in $Y\Strat(X/S)$, the morphism $g_E^*:g^*E_T\to E_{T'}$ (\cite[III, (1.1.2)]{berthelot2006cohomologie}) is an isomorphism in $\AR(\Mod(O_{T'}))$. Let \[\iota:\ProCris(X/S)_{Y\Strat}\hookrightarrow \AR(\Mod(Y\Strat(X/S),O_{X/S}))\] be the full subcategory consisting of Artin-Rees pro-crystals.  Let $C_{X/S,Y\Strat}\subset \ProCris(X/S)_{Y\Strat}$ be the full subcategory consisting of crystals in $\Mod(O_{X/S})$ on $Y\Strat(X/S)$. 	An object of $C_{X/S,Y\Strat}$  is called a \emph{crystal in $O_{X/S}$-modules}. \end{df} 

\begin{df}\label{df:Gro}
 Define a functor $\Gro:\Diff(Y/S)\to \ProCris(X/S)_{Y\Strat}$ as follows. For every $(U,T)\in Y\Strat(X/S)$ and $n\ge0$, let $a_n:\Delta_U^n(T\times_SY)\to T$ and $b_n:\Delta_U^n(T\times_SY)\to Y$ be the projections. For every $O_Y$-module $E$,  
let $\Gro(E)_T$ be the projective system $(a_{n*}b_n^*E)_{n\ge0}$. 
For a differential operator $D:E\to F$ of order $\le d$, let $u:P^d_{Y/S}\otimes_{O_Y}E\to F$ be the corresponding morphism of $O_Y$-modules. Since the inclusion $Y\to \Delta_Y^d(Y^2)$ is a thickening of order $\le d$, so is the base change $\Delta_U^n(T\times_SY)\to \Delta_U^n(T\times_SY)\times_Y\Delta_Y^d(Y^2)$. Hence, the composition $U\to \Delta_U^n(T\times_SY)\times_Y\Delta_Y^d(Y^2)$ is a thickening of order $\le n+d$. Thus, it induces natural morphism \begin{equation}\label{eq:3Delta}\Delta_U^n(T\times_SY)\times_Y\Delta_Y^d(Y^2)\to \Delta_U^{n+d}(T\times_SY)\end{equation} fitting into a commutative diagram \[\begin{tikzcd}
	U \arrow[r, hook] \arrow[d, "\Id"] & \Delta_U^n(T\times_SY) \arrow[r, hook]     & {\Delta_U^n(T\times_SY)\times_{b_n,Y,p_0}\Delta_Y^d(Y^2)} \arrow[d, "{(a_n,\pr)}"] \arrow[ld, dashed] \\
	U \arrow[r, hook]                  & \Delta_U^{n+d}(T\times_SY) \arrow[r, hook] & T\times_SY.                                                                                           
\end{tikzcd}\]Then \eqref{eq:3Delta} induces a natural morphism $(a_{n+d})_*b_{n+d}^*E\to (a_n)_*b_n^*(P_{Y/S}^d\otimes_{O_Y}E)$ in $\Mod(O_T)$. The compositions  \[(a_{n+d})_*b_{n+d}^*E\to (a_n)_*b_n^*(P_{Y/S}^d\otimes_{O_Y}E) \overset{(a_n)_*b_n^*u}{\to} a_{n*}b_n^*F\quad (n\ge0)\] define a morphism $\Gro(E)_T\to \Gro(F)_T$ in $\AR\Mod(O_T)$. As $d$ is independent of $T$, one gets a morphism $\Gro(E)\to \Gro(F)$ in $\ProCris(X/S)_{Y\Strat}$.\end{df}

 \begin{df}\label{Gro L}\label{df lineraizaton}
Let $\lim:\AR\Mod(O_{X/S})\to \Mod(Y\Strat(X/S),O_{X/S})$ be the limit functor. 	The composition 
		\[L:\Diff(Y/S)\overset{\Gro}{\to} \AR\Mod(Y\Strat(X/S), O_{X/S})\overset{\lim}{\to} \Mod(Y\Strat(X/S),O_{X/S})\]
 is called the \emph{linearization functor}.\end{df}
\begin{rk}Let $\Cart$ be the category of families $(M_{(U,T)})_{(U,T)\in Y\Strat(X/S)}$, where $M_{(U,T)}\in \AR\Mod(O_T)$, such that for every morphism $g:(U'.T')\to (U,T)$ in $Y\Strat(X/S)$, there is an associated transition \emph{isomorphism} $g_M^*:g^*M_{(U,T)}\iso M_{(U',T')}$ in $\AR\Mod(O_{T'})$, and the transition isomorphisms satisfying the properties similar to those in \cite[III, 1.1.4]{berthelot2006cohomologie}. A morphism $(M_{(U,T)})_{(U,T)\in Y\Strat(X/S)}\to (M'_{(U,T)})_{(U,T)\in Y\Strat(X/S)}$ in $\Cart$ means a family of morphisms $M_{(U,T)}\to M'_{(U,T)}$ in $\AR\Mod(O_T)$ for all $(U,T)\in Y\Strat(X/S)$ that are compatible with the transition isomorphisms. 
There is a natural functor $\ev:\ProCris(X/S)_{Y\Strat}\to \Cart$.  It is not an equivalence. For example, for every $n\ge0$, let $B_n:=O_{X/S}/J_{X/S}^{n+1}$. Then the natural projective system $\dots\to B_{n+1}\to B_n\to\dots \to B_0$ defines an object $B$ of $\ProCris(X/S)_{Y\Strat}$. The natural morphism $q:O_{X/S}\to B$ in $\ProCris(X/S)_{Y\Strat}$ is not an isomorphism. For every $(U,T)\in Y\Strat(X/S)$, $q_T:O_T\to B_T$ is an isomorphism in $\AR\Mod(O_T)$,
so $\ev(q):\ev(O_{X/S})\to \ev(B)$ is an isomorphism in $\Cart$.

By \cite[IV, Lemme~1.6.1 i)]{berthelot2006cohomologie}, there is a natural functor  $\Phi:\StratAR(O_Y)\to \Cart$.
It restricts to a functor \begin{equation}\label{strat-crystal}\Strat(O_Y)\to C_{X/S,Y\Strat}.\end{equation}One can prove that there is a natural isomorphism of functors \begin{equation}\label{eq:GroPhi}\ev\circ \Gro\cong\Phi\circ Q^0:\Diff(Y/S)\to \Cart.\end{equation} Let $\lim:\Cart\to \Mod(Y\Strat(X/S),O_{X/S})$ be the functor sending $(M_{(U,T)})_{(U,T)\in Y\Strat(X/S)}$ to the family $(\lim M_{(U,T)})_{(U,T)\in Y\Strat(X/S)}$.  There is a natural isomorphism of functors $\lim\circ \ev\cong \lim\circ\iota:\ProCris(X/S)_{Y\Strat}\to \Mod(Y\Strat(X/S),O_{X/S})$.
\end{rk}
\begin{rk}\label{rk:linearization smooth whole Inf}
If $Y\to S$ is quasi-smooth, then $\Gro$ takes values in Artin-Rees pro-crystals not merely on $Y\Strat(X/S)$ but also on the whole $\Inf(X/S)$. Similarly,  $L$ takes values in $\Mod(\Inf(X/S),O_{X/S})$. \end{rk} By \eqref{eq:GroPhi}, for every $O_Y$-module $E$, every $(U,T)\in Y\Strat(X/S)$ and every morphism $h:T\to Y$ with $h|_U=g|_U$, there is a canonical isomorphism\begin{equation}\label{Gro_T}
\Gro(E)_{(U,T)}\cong h^*(P_{Y/S}^{\bullet}\otimes_{O_Y}E)
\end{equation}in $\AR\Mod(O_T)$.  By \cite[III, Proposition 1.1.5]{berthelot2006cohomologie}, there is an isomorphism \begin{equation}\label{L(E)_T}
L(E)_{(U,T)} =\lim \Gro(E)_{(U,T)}=\lim_{n\ge0}h^*\left(Q^0(E)^n\right)=\lim_{n\ge0}h^*(P_{Y/S}^n\otimes_{O_Y}E)\end{equation}  in $\Mod(O_T)$.
Then $L(O_Y)$ is a sheaf of rings on the stratifying site $Y\Strat(X/S)$, and $L(E)$ is naturally an $L(O_Y)$-module.  
In the notation of Definition \ref{df:Gro}, for every $(U,T)\in Y\Strat(X/S)$ and $n\ge0$, by adjunction, the natural isomorphisms $a_n^*O_T\cong P_U^n(T\times_SY)\cong b_n^*O_Y$ induce a morphism $O_T\to a_{n*}b_n^*O_Y$ in $\Mod(O_T)$. Thus, one obtains a natural co-augmentation morphism \begin{equation}\label{eq:OtoGro(O)}
O_{X/S}\to \Gro(O_Y)
\end{equation} in $\ProCris(X/S)_{Y\Strat}$. Taking limit, one has a morphism \begin{equation}\label{eq:O-L(O)}O_{X/S}\to L(O_Y)\end{equation}
of sheaves of rings on $Y\Strat(X/S)$. Its evaluation $O_T\to \lim_nh^*P_{Y/S}^n$ at $(U,T)\in Y\Strat(X/S)$ is a right inverse of $\lim_nh^*P_{Y/S}^n\to O_T$, which is induced by the augmentation morphisms $(P_{Y/S}^n\to O_Y)_{n\ge0}$. In particular, \eqref{eq:O-L(O)} is injective.

By \cite[IV, Lemme 3.2.5]{berthelot2006cohomologie}, for every $n\ge0$, the composition \[O_Y\overset{d_0^{n+1}}{\to}P_{Y/S}^{n+1}\overset{Q^0(d)}{\to}P_{Y/S}^n\otimes \Omega_{Y/S}^1\] is zero, so the composition of horizontal morphisms $O_Y\to Q^0(O_Y)\to Q^0(\Omega_{Y/S}^1)$  in $\AR(\Mod(O_Y))$ is zero. Therefore, the corresponding composition of morphisms of crystals \[O_{X/S}\overset{\eqref{eq:OtoGro(O)}}{\to} \Gro(O_Y)\to \Gro(\Omega_{Y/S}^1)\] vanishes. Let $M$ be an $O_Y$-module with an integrable connection $\nabla:M\to M\otimes_{O_Y}\Omega_{Y/S}^1$ relative to $S$. By \cite[p.165]{berthelot2006cohomologie}, $M\otimes_{O_Y}\Omega_{Y/S}^{\bullet}$ is a differential complex of order $\le 1$. Then from \cite[IV, Proposition 3.2.7]{berthelot2006cohomologie}, $\Gro(M\otimes_{O_Y}\Omega_{Y/S}^{\bullet})$ and hence $L(M\otimes_{O_Y}\Omega_{Y/S}^{\bullet})$ are complexes. 
Thus, there is a canonical morphism \begin{equation}\label{eq:OtoLOmega}
O_{X/S}\to \Gro(\Omega_{Y/S}^{\bullet}) 
\end{equation} in $\Ch^{\ge0}(\AR(\Mod(Y\Strat(X/S),O_{X/S})))$.  Passing to limit, it induces a canonical morphism \begin{equation*}
O_{X/S}\to L(\Omega_{Y/S}^{\bullet})
\end{equation*} in $\Ch^{\ge0}(\Mod( Y\Strat(X/S),O_{X/S} ))$.
\subsection{A canonical ideal of $L(O_Y)$}\label{sec:idealK}We introduce an ideal $K\subset L(O_Y)$ which is involved in the filtered version of Poincaré's lemma. The reader uninterested with the filtrations can skip Section \ref{sec:idealK}. 
\begin{lm}\label{lm:Gro(Otoi*O}Let $g:X\to Y$  be a morphism of schemes over a scheme $S$. Let $\Alg(Y\Strat(X/S),O_{X/S})$ be the category of $O_{X/S}$-algebras on $Y\Strat(X/S)$.
Then there is a canonical morphism \begin{equation}\label{Gro(O)-j*i*O}\phi:\Gro(O_Y)\to j^*i_{X/S*}O_X\end{equation} in $\AR\Alg(Y\Strat(X/S),O_{X/S})$. It induces a surjective morphism \begin{equation}\label{eq:L(O)toi*O}
	L(O_Y)\to  j^*i_{X/S*}O_X
\end{equation} of $O_{X/S}$-algebras on $Y\Strat(X/S)$.
\end{lm}\begin{proof}Pulling back the surjective morphism $(P_{Y/S}^n)_{n\ge0}\to O_Y$ in $\Mod(O_Y)^{\N}$ 
along $g:X\to Y$,  one has a surjective morphism \begin{equation}\label{g*PY-OX}
	(g^*P_{Y/S}^n)_{n\ge0}\to O_X
\end{equation} in $\Mod(O_X)^{\N}$. By \eqref{Gro_T}, one has $\Gro(O_Y)_{(X,X)}=(g^*P_{Y/S}^n)_{n\ge0}$ in $\AR\Mod(O_X)$. From \cite[\href{https://stacks.math.columbia.edu/tag/077I}{Tag 077I}]{stacks-project}, as the inclusion functor $Y\Strat(X/S)\to \Inf(X/S)$ is fully faithful, the canonical morphism \[\Gro(O_Y)\iso j^*j_!\Gro(O_Y)\] in $\AR\Mod(Y\Strat(X/S),O_{X/S})$ is an isomorphism. Therefore, the canonical morphism \[\Gro(O_Y)_{(X,X)}\iso i_{X/S}^*j_!\Gro(O_Y)\] in $\AR\Mod(O_X)$ is an isomorphism. Combining it with \eqref{g*PY-OX}, one has a morphism $i_{X/S}^*j_!\Gro(O_Y)\to O_X$ in   $\AR\Mod(O_X)$.
By adjunction, it induces morphisms \eqref{Gro(O)-j*i*O} and \eqref{eq:L(O)toi*O}. The composition of \eqref{eq:O-L(O)} and \eqref{eq:L(O)toi*O} is the natural surjective morphism $O_{X/S}\to j^*i_{X/S*}O_X$, so \eqref{eq:L(O)toi*O} is surjective. 
\end{proof}
In the notation of Lemma \ref{lm:Gro(Otoi*O},  let $\cK$ be the kernel of \eqref{Gro(O)-j*i*O} in  $\AR\Mod(Y\Strat(X/S), O_{X/S})$, which is an abelian category.  Let $K$ be the kernel of \eqref{eq:L(O)toi*O} in the abelian category $\Mod(Y\Strat(X/S), O_{X/S})$. Then $K$ is an ideal of $L(O_Y)$ and $K=\lim\cK$. We give a concrete description of $\cK$. For every integer $n\ge0$, let $H_n:=\ker(P_{Y/S}^n\to O_Y)$ be the kernel of the augmentation morphism, i.e., the ideal sheaf of the nilpotent thickening $Y\hookrightarrow \Delta_Y^n(Y^2)$. For an object $(U,T)\in Y\Strat(X/S)$ and a \emph{chosen} morphism $h:T\to Y$ with $h|_U=g|_U$, let $K_{n,(U,T)}=K_{n,T}$ be the kernel of the morphism $h^*Q^0(O_Y)^n\to O_U$, which is an ideal of $h^*P_{Y/S}^n$. With the left structure of $O_T$-module, $K_{n,T}$ is  quasi-coherent. 
 Then $(K_{n,(U,T)})_{n\ge0}\in \Mod(O_T)^{\N}$ represents $\cK_{(U,T)}\in \AR\Mod(O_T)$.  By \cite[III, Proposition 1.1.5]{berthelot2006cohomologie},  for left structures one has \begin{equation*}
K_{(U,T)}=\lim_nK_{n,(U,T)}
\end{equation*} in $\Mod(O_T)$. By construction, one has \begin{equation}\label{eq:Kn}K_{n,(U,T)}=J_{X/S,(U,T)}\oplus h^*H_n.\end{equation} Therefore, one has $K_{(U,T)}=J_{X/S,(U,T)}\oplus \lim_nh^*H_n$ as an $O_T$-module.

 \section{Filtered Poincaré lemma}\label{sec:Poincare}
We shall prove a Poincaré lemma, which ensures that one can use the linearization functor to compute infinitesimal cohomology.  Ignoring filtrations, one may skip Remark \ref{rk:filtrationinPoincare} and take $q=0$ throughout Section \ref{sec:Poincare}.

\begin{rk}\label{rk:filtrationinPoincare}Let $X\to Y$ be a morphism of schemes over a scheme $S$. For an $O_{X/S}$-module $M$ on $Y\Strat(X/S)$, we define a filtration of the complex $M\otimes_{O_{X/S}}\Gro(\Omega^{\bullet}_{Y/S})\in \Ch\left(\AR\Mod(Y\Strat(X/S),O_{X/S})\right) $  as follows.
	By \eqref{eq:Kn} and \cite[IV, Lemme 3.2.5]{berthelot2006cohomologie}, for every $k\ge0$, the inverse system of morphisms \[\{Q^0(d):P^{n+1}_{Y/S}\otimes_{O_Y}\Omega_{Y/S}^k\to P^n_{Y/S}\otimes \Omega_{Y/S}^{k+1}\}_{n\ge0}\]  induces  a morphism \[\Gro(d):\cK^{q+1}\cdot \Gro(\Omega_{Y/S}^k)\to \cK^q\cdot \Gro(\Omega_{Y/S}^{k+1})\] for every $q\ge0$.  Thus, one gets a subcomplex $F^q\Gro(\Omega_{Y/S}^{\bullet})$ of $\Gro(\Omega_{Y/S}^{\bullet})$, whose $k$-th term is $\cK^{q-k}\cdot \Gro(\Omega_{Y/S}^k)$. (By convention, $\cK^i=\Gro(O_Y)$ when $i\le0$.)
	
	By \eqref{eq:Kn}, the morphism \eqref{eq:OtoGro(O)} restricts to a morphism $J_{X/S}^q\to \cK^q$ in $\AR\Mod(Y\Strat(X/S),O_{X/S})$. Thus, the morphism of complexes \eqref{eq:OtoLOmega} restricts to a morphism \begin{equation}\label{V2.1.11}
		J_{X/S}^q\to F^q\Gro(\Omega_{Y/S}^{\bullet}). 
	\end{equation}
	Let \begin{equation}\label{fil M@Gro(Omega)}F^q(M\otimes_{O_{X/S}}\Gro(\Omega^{\bullet}_{Y/S})  )\end{equation} be  the image of the morphism ($\Id_M$ tensor product with the inclusion) \[M\otimes_{O_{X/S}}F^q\Gro(\Omega^{\bullet}_{Y/S}) \to M\otimes_{O_{X/S}}\Gro(\Omega^{\bullet}_{Y/S}) \] in $\Ch^{\ge0}(\AR\Mod(O_{X/S}))$. Its $k$-th term  is the image of \[M\otimes_{O_{X/S}}\cK^{q-k}\cdot\Gro(\Omega_{Y/S}^k)\to M\otimes_{O_{X/S}}\Gro(\Omega_{Y/S}^k) \] in $\AR\Mod(O_{X/S})$. Then \eqref{V2.1.11} induces a canonical morphism \begin{equation}\label{V(2.1.12)}
		J_{X/S}^q\cdot M\to F^q\left(M\otimes_{O_{X/S}}\Gro(\Omega_{Y/S}^{\bullet}   )   \right).
\end{equation}\end{rk}
 Theorem \ref{thm:filt Poincare} is a filtered Poincaré lemma.  In the special case where $S=\Spec \C$, $X$ is a scheme separated \emph{smooth} of finite type over $\C$, $X\to Y$ is the identity, $M=O_{X/S}$, $q=0$ and $(U,T)=(X,X)$, the result is due to Fiorot \cite[Lemma 1]{fiorot11differential}. We need the case that $X$ is \emph{singular} over $\C$ to prove Theorem \ref{thm:Gro conj}.
\begin{thm}\label{thm:filt Poincare}
	Let $g:X\to Y$ be a morphism of schemes over a scheme $S$. Assume that $Y\to S$ is smooth, and that $X$ is a scheme over $\Q$. Let $M$ be an $O_{X/S}$-module on $\Inf(X/S)$. Then for every $(U,T)\in\Inf(X/S)$ and every $q\ge0$, \eqref{V(2.1.12)} induces a resolution 
\[(J_{X/S}^q\cdot M)_T\to \left(F^q(M\otimes_{O_{X/S}}\Gro(  \Omega_{Y/S}^{\bullet}   ))   \right)_T.\] 
\end{thm}\begin{proof}
We prove that this  complex belonging to $\Ch^+(\AR\Mod(O_T))$ 
	is locally homotopic to zero. This property is local in $T$. We shall shrink $T$ to prove that the complex is represented by an object of $\Ch^+(\Mod(O_T)^{\N})$,  whose levels in $\Ch^+(\Mod(O_T))$ are homotopic to zero. 
	
Because $Y\to S$ is quasi-smooth,	 shrinking $T$ one may assume that there is morphism $h:T\to Y$ over $S$ with $h|_U=g|_U$. As $Y\to S$ is differentially smooth, shrinking $Y$ one may find $y_1,\dots,y_t\in \Gamma(Y,O_Y)$ such that $\Omega_{Y/S}^1=\oplus_{i=1}^tO_Ydy_i$. For every $1\le i\le t$, let $\eta_i\in\Gamma(Y,P^{\infty}_{Y/S})$ be the image of the global section $1\otimes y_i-y_i\otimes 1$ under the morphism $O_Y\otimes_{O_S}O_Y\to P^{\infty}_{Y/S}$. 
	
	Let $\fm=(\eta_1,\dots,\eta_t)$, which is an ideal sheaf in $O_Y[\eta_1,\dots,\eta_t]=O_{\bA_Y^t}$. Then by a slight variant of \cite[I, Corollaire 4.5.3 i)]{berthelot2006cohomologie}, for every $n\ge0$, one has \[P^n_{Y/S}=\frac{O_Y[\eta_1,\dots,\eta_t]}{\fm^{n+1}}\] as  sheaves of rings on $Y$, and these identifications are compatible with the projections $P^{n+1}_{Y/S}\to P^n_{Y/S}$.
	
	Consider the isomorphism \[P^n_{Y/S}\otimes_{O_Y}\Omega_{Y/S}^1\iso \frac{O_Y[\eta_1,\dots,\eta_t]}{\fm^{n+1}}\otimes_{O_{\bA_Y^t}}\Omega^1_{\bA_Y^t/Y},\quad 1\otimes dy_i\mapsto 1\otimes d\eta_i.\]
	For every integer $k\ge0$, it induces an isomorphism of $O_Y$-modules\begin{equation}\label{V(2.1.1)}P^n_{Y/S}\otimes_{O_Y}\Omega_{Y/S}^k\iso \frac{O_Y[\eta_1,\dots,\eta_t]}{\fm^{n+1}}\otimes_{O_{\bA_Y^t}}\Omega^k_{\bA_Y^t/Y}.\end{equation}
	By definition, the Artin-Rees $O_T$-pro-module $\Gro(\Omega_{Y/S}^k)_T$ can be represented by the inverse system \[\{h^*(P^{n-k}_{Y/S}\otimes_{O_Y}\Omega_{Y/S}^k)\}_{n\ge k}.\] From \eqref{V(2.1.1)}, this system  is identified with another inverse system \begin{equation}\label{Gro(Omega)_T}\{\frac{O_T[\eta_1,\dots,\eta_t]}{\fm^{n-k+1}}\otimes_{O_{\bA_T^t}}\Omega^k_{\bA_T^t/T}\}_{n\ge k}.\end{equation}	
	
	Consider the object \begin{equation}\label{eq-V213}O_T[\eta_1,\dots,\eta_t]/\fm^{\bullet+1}\otimes_{O_{\bA_T^t}}\Omega^{\bullet}_{\bA_T^t/T}\end{equation} of $\Ch^{\ge0}(\Mod(T,O_S)^{\N})$. 	  Its $k$-th term of the $n$-th level is $O_T[\eta_1,\dots,\eta_t]/\fm^{n-k+1}\otimes_{O_{\bA_T^t}}\Omega^k_{\bA_T^t/T}$, and the differential \[d^k:O_T[\eta_1,\dots,\eta_t]/\fm^{n-k+1}\otimes_{O_{\bA_T^t}}\Omega^k_{\bA_T^t/T}\to O_T[\eta_1,\dots,\eta_t]/\fm^{n-k}\otimes_{O_{\bA_T^t}}\Omega^{k+1}_{\bA_T^t/T}\] is induced by the ``pro-connection''
	\[\nabla:O_T[\eta_1,\dots,\eta_t]/\fm^{n-k+1}\to O_T[\eta_1,\dots,\eta_t]/\fm^{n-k}\otimes_{O_{\bA_T^t}}\Omega^1_{\bA_T^t/T},\quad \eta_i^r\mapsto r\eta_i^{r-1}\otimes d\eta_i.\]From \cite[IV, Lemme 3.2.5]{berthelot2006cohomologie}, the identifications given by \eqref{Gro(Omega)_T} are compatible with differentials, so $\Gro(\Omega_{Y/S}^{\bullet})_T$ is represented by \eqref{eq-V213}. 
	
	Similarly,  $\left(F^q(M\otimes_{O_{X/S}}  \Gro(\Omega_{Y/S}^{\bullet}))\right)_T$ is represented by an inverse system \[F^q(M_T\otimes_{O_T}\frac{O_T[\eta_1,\dots,\eta_t]}{\fm^{\bullet+1}}\otimes_{\bA_T^t}\Omega^{\bullet}_{\bA_T^t/T})\]
	of complexes, whose $k$-th therm of the $n$-th level is the image of \[M_T\otimes_{O_T}K_{n-k,T}^{q-k}\cdot(\frac{O_T[\eta_1,\dots,\eta_t]}{\fm^{n-k+1}}\otimes_{O_{\bA_T^t}}\Omega^k_{\bA_T^t/T})\to
	M_T\otimes_{O_T}\frac{O_T[\eta_1,\dots,\eta_t]}{\fm^{n-k+1}}\otimes_{O_{\bA_T^t}}\Omega^k_{\bA_T^t/T}.\]
	
	As $X$ is a scheme over $\Q$, so is $U$. As $U\hookrightarrow T$ is surjective,	$T$ is also a scheme over $\Q$. Therefore, by Lemma \ref{lm:algPoincar},  \[0\to J_{X/S,T}^q\cdot M_T\to F^q(M_T\otimes_{O_T}\frac{O_T[\eta_1,\dots,\eta_t]}{\fm^{\bullet+1}}\otimes_{\bA_T^t}\Omega^{\bullet}_{\bA_T^t/T}) \] is homotopic to zero, which finishes the proof. 
\end{proof}\begin{lm}\label{lm:algPoincar}
	Let $A$ be a commutative $\Q$-algebra. Let $J$ be an ideal of $A$. Let $B=A[\eta_1,\dots,\eta_t]$ be a polynomial algebra over $A$. Let $\fm=(\eta_1,\dots,\eta_t)\subset B$. For every $n\ge0$, let $C_n=B/\fm^{n+1}$. Let $K_n$ be the ideal of $C_n$ generated by $J$ and $\fm$. For every $q\ge0$, 
	let $F^q(C_{\bullet}\otimes_B\Omega_{B/A}^{\bullet})$ be a subcomplex of $C_{\bullet}\otimes_B\Omega_{B/A}^{\bullet}\in \Ch(\Mod(A)^{\N})$, where the $k$-th term of the $n$-th level complex is $K_{n-k}^{q-k}\cdot(C_{n-k}\otimes_B\Omega_{B/A}^k)$. Let $M$ be an $A$-module.
	Let $F^q(M\otimes_AC_{\bullet}\otimes_B\Omega_{B/A}^{\bullet} )$ be the image of \[M\otimes_AF^q(C_{\bullet}\otimes_B\Omega_{B/A}^{\bullet}) \to M\otimes_AC_{\bullet}\otimes_B\Omega_{B/A}^{\bullet}.\]
	Then   the $A$-linear complex \begin{equation}\label{eq-filtPoinc}
		0\to J^q\cdot M\to F^q(M\otimes_AC_{\bullet}\otimes_B\Omega_{B/A}^{\bullet} )
	\end{equation} is homotopic to zero.
\end{lm}\begin{proof}
	The $n$-th level of \eqref{eq-filtPoinc} is  \[0\to J^q\cdot M\to K_n^q\cdot(M\otimes_AC_n)\to K_{n-1}^{q-1}\cdot(M\otimes_AC_{n-1}\otimes_B\Omega_{B/A}^1)\to\dots\to K_{n-t}^{q-t}\cdot(M\otimes_AC_{n-t}\otimes_B\Omega_{B/A}^t)\to0.\]
	
	First, we construct a homotopy for  \eqref{eq-filtPoinc} with $M=A$ and $q=0$, i.e., the complex belonging to $\Ch(\Mod(A)^{\N})$ \begin{equation}\label{eq-V212}0\to A\to C_{\bullet}\otimes_B\Omega_{B/A}^{\bullet} .\end{equation} For an \emph{ordered} subset $I=\{i_1,\dots,i_p\}$ of $\{1,\dots,t\}$, let $d\eta_I=d\eta_{i_1}\wedge\dots \wedge d\eta_{i_p}$. For every $p\in \Z_{>0}$, define an $A$-linear map \begin{gather*}h_p=h_p(n):C_{n-p}\otimes_B\Omega_{B/A}^p\to C_{n-p+1}\otimes_B\Omega_{B/A}^{p-1},\\ \eta^{\alpha}\otimes d\eta_I\mapsto \frac{1}{p+|\alpha|}\sum_{m=1}^p(-1)^{m+1} \eta^{\alpha}\eta_{i_m}\otimes d\eta_{i_1}\wedge\dots \widehat{d\eta}_{i_m}\dots \wedge d\eta_{i_p},\end{gather*}where $\alpha=(\alpha_1,\dots,\alpha_t)\in \N^t$ is a multi-index, and $\eta^{\alpha}=\eta_1^{\alpha_1}\dots \eta_t^{\alpha_t}$. It is well-defined as $p+|\alpha|$ is invertible in $A$.  Define a morphism of $A$-algebras \[h_0=h_0(n):C_n\to A,\quad\eta_i\mapsto0, \quad (i=1,\dots,t).\] 
	
	By computation, we prove that the $h_{\bullet}(n)$ form a homotopy for the complex \begin{equation}\label{Poincare ABC}0\to A\to C_n\to C_{n-1}\otimes_B\Omega_{B/A}^1\to \dots \to C_{n-t}\otimes_B\Omega_{B/A}^t\to0,\end{equation} which is the $n$-th level of the inverse system \eqref{eq-V212}. 
	Let $e_j=(0,\dots,0,1,0,\dots,0)\in \N^t$, where $1$ is at the $j$-th place. As an endomorphism $C_{n-p}\otimes_B\Omega_{B/A}^p\to C_{n-p}\otimes_B\Omega_{B/A}^p$, 
	we have \begin{align*}
		&d^{p-1}\circ h_p(\eta^{\alpha}\otimes d\eta_I) \\
		=&\frac{1}{p+|\alpha|} \sum_{m=1}^p(-1)^{m+1}d^{p-1}(\eta^{\alpha}\eta_{i_m}\otimes d\eta_{i_1}\wedge\dots \widehat{d\eta}_{i_m}\dots \wedge d\eta_{i_p})\\
		=&\frac{1}{p+|\alpha|}\sum_{m=1}^p(-1)^{m+1}\left(
		(\alpha_{i_m}+1)\eta^{\alpha}\otimes d\eta_{i_m}\wedge d\eta_{i_1}\wedge\dots \widehat{d\eta}_{i_m}\dots\wedge d\eta_{i_p}\right.\\
		& \qquad\qquad\qquad\qquad\quad + \sum_{j\notin I}\left.\alpha_j\eta^{\alpha-e_j}\eta_{i_m}\otimes d\eta_j\wedge d\eta_{i_1}\wedge\dots \widehat{d\eta}_{i_m}\dots \wedge d\eta_{i_p}\right)\\
		=&\frac{1}{p+|\alpha|}\sum_{m=1}^p\left(   (\alpha_{i_m}+1)\eta^{\alpha}\otimes d\eta_I \right.\\
		&\qquad\qquad\qquad+(-1)^{m+1}\sum_{j\notin I}\left.\alpha_j\eta^{\alpha-e_j}\eta_{i_m}\otimes d\eta_j\wedge d\eta_{i_1}\wedge\dots \widehat{d\eta}_{i_m}\dots \wedge d\eta_{i_p}  \right).
	\end{align*}
	
	We have \begin{align*}
		&h_{p+1}\circ d^p(\eta^{\alpha}\otimes d\eta_I)\\
		=&h_{p+1} \left( \sum_{1\le j\le t, j\notin I}(\alpha_j\eta^{\alpha-e_j}\otimes d\eta_j\wedge d\eta_I)\right)\\
		=&\sum_{1\le j\le t, j\notin I}  \frac{\alpha_j}{p+1+|\alpha-e_j|}\left(   \eta^{\alpha}\otimes d\eta_I\right.\\
		&\qquad\qquad\qquad\qquad\qquad+\sum_{1\le m\le p}(-1)^m\eta^{\alpha-e_j}  \left.\eta_{i_m}\otimes d\eta_j\wedge   d\eta_{i_1}\wedge\dots \widehat{d\eta}_{i_m}\dots \wedge d\eta_{i_p}\right).
	\end{align*}Therefore, we have \[(d^{p-1}\circ h_p+h_{p+1}\circ d^p)(\eta^{\alpha}\otimes d\eta_I)=
	\frac{1}{p+|\alpha|}\left(\sum_{m=1}^p(\alpha_{i_m}+1)   +\sum_{j\notin I}\alpha_j\right)\eta^{\alpha}\otimes d\eta_I=\eta^{\alpha}\otimes d\eta_I.\]Thus, the family $\{h_p(n)\}$ is a homotopy for the complex \eqref{Poincare ABC}.
	
	By construction, for fixed $p$, the $h_p(n)$ are compatible, so they define an $A$-linear morphism $h_p:C_{\bullet-p}\otimes_B\Omega_{B/A}^p\to C_{\bullet-p+1}\otimes_B\Omega_{B/A}^{p-1}$ of inverse systems. Tensoring with $\id_M$, one gets a homotopy for the complex \begin{equation}\label{eq-MfilPoin}
		0\to M\to M\otimes_AC_{\bullet}\otimes_B\Omega_{B/A}^{\bullet},
	\end{equation} which is \eqref{eq-filtPoinc} with $q=0$. For general $q$, since $K_n^q$ is generated by elements of the form $a\eta^{\alpha}$ ($|\alpha|\le q$ and $a\in J^{q-|\alpha|}$), $h_p(n)$ induces a  
	morphism \[K_{n-p}^{q-p}\cdot(M\otimes_AC_{n-p}\otimes_B\Omega_{B/A}^p)\to K_{n-p+1}^{q-p+1}\cdot(M\otimes_AC_{n-p+1}\otimes_B\Omega_{B/A}^{p-1}).\]Therefore, the constructed homotopy for \eqref{eq-MfilPoin} restricts to a homotopy of the subcomplex \eqref{eq-filtPoinc}.
\end{proof}
	\section{Čech-Alexander complex}\label{CA cplex}We  show that the  cohomology on the stratifying topos can be computed as the cohomology of a cosimplicial Zariski sheaf. Let $\iota:X\hookrightarrow Y$ be an \emph{immersion} of schemes over a scheme $S$.
Given an $O_{X/S}$-module $F$, we recall the construction of the Čech-Alexander complex $\CA_Y^{\bullet}(F)$. 

For every integer $v\ge0$, let $Y^{v+1}_S:=Y\times_S\times\dots\times_SY$ be the $(v+1)$-fold fiber product of $Y$ over $S$. Let $\Delta^{v+1}:Y\to Y^{v+1}_S$ be the diagonal immersion. For every integer $i\ge0$, let $j^i(v+1):\Delta_X^i(Y^{v+1})\hookrightarrow Y^{v+1}_S$ be the $i$-th infinitesimal neighborhood of $X$ for the composed immersion \[X\overset{\iota}{\to}Y\overset{\Delta^{v+1}}{\to}Y^{v+1}_S\] in the sense of \cite[Définition 16.1.2]{EGAIV4}. Then the inclusion $X\hookrightarrow \Delta_X^i(Y^{v+1})$ is a nilpotent thickening. For each of the $v+1$ projections $p:Y^{v+1}_S\to Y$, $p\circ j^i(v+1):\Delta_X^i(Y^{v+1})\to Y$ is a morphism over $S$ whose restriction to $X$ is $\iota:X\to Y$. Therefore, $X\hookrightarrow \Delta_X^i(Y^{v+1})$ is an object of $Y\Strat(X/S)$.

For a sheaf of sets $E$ on $Y\Strat(X/S)$, we define a cosimplicial sheaf of sets on $X$, denoted by $\CA_Y^{\bullet}(E)$ and called the \emph{Čech-Alexander complex} of $E$ relative to $\iota:X\to Y$. For every integer $v\ge0$,  set 
\begin{equation}\label{CAYv(E)}\CA_Y^v(E):=\lim_iE_{(X,\Delta_X^i(Y^{v+1}))}\end{equation} in $\Sh(X)$, where every sheaf $E_{(X,\Delta_X^i(Y^{v+1}))}$ on $\Delta_X^i(Y^{v+1})$ is considered as a sheaf on $X$ via the homeomorphism $X\hookrightarrow \Delta_X^i(Y^{v+1})$. By \cite[III, Proposition 1.1.5]{berthelot2006cohomologie}, the resulting functor \[\CA_Y^v:\Sh(Y\Strat(X/S))\to \Sh(X)\]is left exact.

We define the linking morphisms of the cosimplicial object $\CA_Y^{\bullet}(E)$. For  integers $v>0$ and $0\le j\le v$, let \[p_j^v:Y^{v+1}_S\to Y^v_S.\quad (y_0,\dots,y_v)\mapsto(y_0.\dots,y_{j-1},y_{j+1},\dots,y_v)\] be the projection skipping the $j$-th factor of $Y^{v+1}_S$. It defines a projective system of morphisms \[\{p_j^v:(X,\Delta_X^i(Y^{v+1}))\to (X,\Delta^i_X(Y^v))\}_i\] in the category $Y\Strat(X/S)$. This system induces a morphism \[\delta_j^v:\CA_Y^{v-1}(E)\to \CA_Y^v(E).\] Consider the immersion \[\iota_j^v:Y^{v+1}_S\to Y^{v+2}_S,\quad (y_0,\dots,y_v)\mapsto (y_0,\dots,y_j,y_j,y_{j+1},\dots,y_v).\] It induces a projective system of morphisms \[\{\iota_j^v:(X,\Delta_X^i(Y^{v+1}))\to (X,\Delta_X^i(Y^{v+2}))\}_i\] in the category $Y\Strat(X/S)$, hence a morphism \[\sigma_j^v:\CA_Y^{v+1}(E)\to \CA_Y^v(E).\] Let $\Delta$ be the category of finite ordered sets. Thus, one obtains a functor \begin{equation*}\CA_Y^{\bullet}(E):\Delta\to \Sh(X),\end{equation*} i.e., a cosimplicial sheaf on $X$. The construction is functorial in $E$, so one gets a functor \[\CA_Y^{\bullet}:\Sh(Y\Strat(X/S))\to \CoSimp(\Sh(X)).\]

In  Lemma \ref{lm:V1.2.5},  if $\iota:X\to Y$ is $\Id_X$,  and if $F$ is an $O_{X/S}$-module  on $\Strat(X/S)$ satisfying the conditions \cite[(1) and (2), p.336]{grothendieck68crystals}, i.e.,\begin{enumerate}[label=(\alph*)]
\item $F$ is  locally quasi-coherent, and
\item for every morphism $(U,T)\to (U',T')$ in $\Strat(X/S)$ with $j:T\hookrightarrow T'$ an immersion, we have $F_T=j^*F_{T'}$,
\end{enumerate}
 then the second isomorphism recovers the last  isomorphism in \cite[p.337]{grothendieck68crystals}.
The assumption of vanishing higher $R^q\lim$ in Lemma \ref{lm:V1.2.5} slightly relaxes Grothendieck's conditions. As we shall apply Lemma \ref{lm:V1.2.5} to $J_{X/S}$, which may not satisfy Grothendieck's condition (2), we need such a mild generalization.
\begin{lm}\label{lm:V1.2.5}Let $\iota:X\hookrightarrow Y$ be an immersion of schemes over a scheme $S$. Let $A$ be a sheaf of rings on $Y\Strat(X/S)$.
	Let $F^{\bullet}\in \Ch^+(\Mod(Y\Strat(X/S),A))$. Assume that for any integers $v\ge0$ and $k$, the inverse system $(F^k_{(X,\Delta_X^i(Y^{v+1}))} )_{i\ge0}$ in $\Ab(X)$ has vanishing $R^q\lim_i$ for all $q>0$. Then there exists a canonical isomorphism \begin{equation}\label{V(1.2.5)}Ru'_{X/S*}F^{\bullet}\cong \CA_Y^{\bullet}(F^{\bullet}) \end{equation}
	in $D^+( X,  \Mod(u'_{X/S*}A)   )$, which is functorial in $F^{\bullet}$. It induces a canonical isomorphism \[R\Gamma((X/S)_{Y\Strat},F^{\bullet})\cong R\Gamma(X, \CA_Y^{\bullet}(F^{\bullet}))\] in $D^+ \left( \Mod (\Gamma((X/S)_{Y\Strat},A))  \right)$.
\end{lm}
\begin{proof}
	By \cite[\href{https://stacks.math.columbia.edu/tag/07A5}{Tag 07A5}]{stacks-project}, $\Mod(A)$ is a Grothendieck abelian category. So it has enough injectives. 
	Then by  \cite[\href{https://stacks.math.columbia.edu/tag/013K}{Tag 013K}]{stacks-project}, as $F^{\bullet}$ is bounded below, there is a complex $I^{\bullet}$ such that each term is an injective object of $\Mod(A)$, and a morphism $F^{\bullet}\to I^{\bullet}$ in  $\Ch^+(\Mod(A))$ that is a quasi-isomorphism. 	The morphism \begin{equation}\label{Ru*F u*I}Ru'_{X/S*}F^{\bullet}\to u'_{X/S*}I^{\bullet}\end{equation} is an isomorphism in $D^+(\Mod (u'_{X/S*}A ) )$. By \cite[V, Lemme 1.2.4]{berthelot2006cohomologie},  for every integer $k$, as $I^k$ is an injective in $\Mod(A)$, there exists a natural resolution $u'_{X/S*}I^k\to \CA_Y^{\bullet}(I^k)$. Therefore, there is a natural morphism \begin{equation}\label{u*I CAI}u'_{X/S*}I^{\bullet} \to \CA_Y^{\bullet}(I^{\bullet})\end{equation} in $\Ch^+(\Mod(u'_{X/S*}A))$ that is a quasi-isomorphism.
	
	We prove that the morphism \begin{equation}\label{CAF CAI}\CA_Y^{\bullet}(F^{\bullet})\to \CA_Y^{\bullet}(I^{\bullet})\end{equation} in $\Ch^+(\Mod(u'_{X/S*}A))$ is a quasi-isomorphism. 
	
	By \cite[III, Proposition 1.1.5]{berthelot2006cohomologie}, for every $v\ge0$,	 the morphism of complexes of projective systems
	\[(  F^{\bullet}_{    (X,\Delta_X^i(Y^{v+1}))   }  )_{i\ge0}\to (  I^{\bullet}_{    (X,\Delta_X^i(Y^{v+1}))   }  )_{i\ge0}\]in $\Ch^+(\Mod(u'_{X/S*}A)^{\N})$ is a quasi-isomorphism.
	By assumption, the termwise limit complex $\CA_Y^v(F^{\bullet})$ represents \[R\lim_iF^{\bullet}_{    (X,\Delta_X^i(Y^{v+1}))   }\in D(u'_{X/S*}A).\]From Lemma \ref{lm:inj->*}, for every integer $k$, the inverse system $(I^k_{(X,\Delta_X^i(Y^{v+1}))} )_{i\ge0}$  satisfies Condition (*)  (Definition \ref{df:cond(*)}). Then by Fact \ref{ft:0bks}, $\CA_Y^v(I^{\bullet})$ represents $R\lim_iI^{\bullet}_{    (X,\Delta_X^i(Y^{v+1}))   }\in D(u'_{X/S*}A)$.
	Therefore, the morphism 
	$\CA_Y^v(F^{\bullet})\to \CA_Y^v(I^{\bullet})$
	in $\Ch^+(\Mod(u'_{X/S*}A))$ is a quasi-isomorphism. The quasi-isomorphisms for variable $v\ge0$ are compatible, so \eqref{CAF CAI} is indeed a quasi-isomorphism. 
	
	Composing the isomorphisms \eqref{Ru*F u*I}, \eqref{u*I CAI} and \eqref{CAF CAI}, one gets an isomorphism $Ru'_{X/S*}F^{\bullet}\to \CA_Y^{\bullet}(F^{\bullet})$ in $D^+(X,u'_{X/S*}A)$. Using that two injective resolutions are homotopy equivalent, one can show that this isomorphism is independent of the choice of the injective resolution $F^{\bullet}\to I^{\bullet}$. Moreover, the isomorphism \eqref{V(1.2.5)} is functorial in $F^{\bullet}$.
\end{proof}In a Grothendieck abelian category $\cA$, an inverse system $(A_i)_{i\ge0}$ satisfying the Mittag-Leffler condition (see, e.g., \cite[\href{https://stacks.math.columbia.edu/tag/0595}{Tag 0595}]{stacks-project}) may  have non-vanishing $R^1\lim_iA_i$. We recall a  condition for sheaves ensuring the vanishing of higher derived limits, due to Grothendieck \cite[Proposition 13.3.1]{EGAIII1}.
\begin{df}\label{df:cond(*)}Let $X$ be a ringed space. We say that an object $(F_i)_{i\ge0}$ of $\Mod(O_X)^{\N}$ satisfies  Condition (*) if there is a base $\cB$ of $X$, such that for every $U\in\cB$,\begin{enumerate}
		\item\label{it:Serrevan} for any integers $p>0$ and $i\ge0$, one has $H^p(U,F_i)=0$; 
		\item\label{it:vanRlim} one has $R^1\lim_i\,F_i(U)=0$.
\end{enumerate}\end{df}\begin{ft}[{\cite[\href{https://stacks.math.columbia.edu/tag/0BKS}{Tag 0BKS}]{stacks-project}}]\label{ft:0bks}
	Let $X$ be a ringed space. Let $(F_i)_{i\ge0}$ be an inverse system of $O_X$-modules satisfying Condition (*). Then $\lim_iF_i\to R\lim_iF_i$ is an isomorphism in $D(\Mod(O_X))$.
\end{ft}
\begin{lm}\label{lm:inj->*}Notation as in Lemma \ref{lm:V1.2.5}. Let $\cB$ be a base for the underlying topological space $X$. Let $I$ be an injective object of $\Mod(Y\Strat(X/S),A)$. Then for every integer $v>0$, the inverse system $\{I_{(X,\Delta_X^i(Y^v))}\}_{i\ge0}$  satisfies Condition (*) relative to $\cB$.
\end{lm}\begin{proof}
	By \cite[VI, Proposition 1.1.5]{berthelot2006cohomologie}, for every integer $i>0$, the $A_{(X,\Delta_X^i(Y^v))}$-module $I_{(X,  \Delta_X^i(Y^v)  )}$ on $\Delta_X^i(Y^v) $ is flasque. Therefore, the underlying abelian sheaf on $X$ is flasque. For every open subset $U$ of $X$ and every integer $i\ge0$, the inclusion \[(U,\Delta_U^i(Y^v))\to (U,\Delta_U^{i+1}(Y^v))\] is a monomorphism in $Y\Strat(X/S)$. By the Yoneda lemma, the canonical functor $Y\Strat(X/S)\to (X/S)_{Y\Strat}$ is left exact. By \cite[V, 4.6]{SGA4-2}, the injective $A$-module $I$ is flasque. Then by \cite[V, Proposition 4.7]{SGA4-2}, the map \[I(U,\Delta_U^{i+1}(Y^v))\to I(U,\Delta_U^i(Y^v))\] is surjective. In particular, the inverse system $\{ I(U,\Delta_U^i(Y^v))\}_i$ satisfies the Mittag-Leffler condition. Then  $\{I_{(X,\Delta_X^i(Y^v))}\}_{i\ge0}$  satisfies Condition (*).
\end{proof} 
\section{Čech-Alexander complex of linearization}%
We compute the composition of the Čech-Alexander functor with the linearization functor in Lemma \ref{lm:V222}. Combined with  Lemma \ref{lm:V1.2.5}, the computation for an immersion $X\hookrightarrow Y$ over $S$ implies that the linearization $L(E)$ of a quasi-coherent sheaf $E$ on $Y$ is acyclic for the functor $u'_{X/S*}$.

\begin{rk}Let $X\to Y$ be a morphism of schemes over a scheme $S$. 
Let $E$ be  an $O_Y$-module with a stratification $\epsilon$ relative to $S$. Let $E\otimes_{O_Y}\Omega_{Y/S}^{\bullet}$ be the de Rham complex with coefficients in $E$.  Let $\cE$ be the  crystal on $Y\Strat(X/S)$ induced by $(E,\epsilon)$ via \eqref{strat-crystal}. 
As in \cite[IV, Proposition 3.1.4]{berthelot2006cohomologie}, one can prove that  there is a canonical  isomorphism \[\Gro(E\otimes_{O_Y}\Omega^{\bullet}_{Y/S})\iso \cE\otimes_{O_{X/S}}\Gro(\Omega^{\bullet}_{Y/S})\] in $\Ch^{\ge0}(\AR\Mod(O_{X/S}))$. For every $q\ge0$, it identifies the subcomplex $F^q(\cE\otimes_{O_{X/S}}\Gro(\Omega^{\bullet}_{Y/S})  )$ defined in \eqref{fil M@Gro(Omega)} with a subcomplex \[F^q\Gro(E\otimes_{O_Y}\Omega^{\bullet}_{Y/S}) \subset \Gro(E\otimes_{O_Y}\Omega^{\bullet}_{Y/S}),\] whose $k$-th term is $\cK^{q-k}\cdot \Gro(E\otimes_{O_Y}\Omega_{Y/S}^k)$. 
From \eqref{V(2.1.12)}, one gets a morphism \begin{equation}\label{p307}J_{X/S}^q\cdot\cE \to F^q\Gro(E\otimes_{O_Y}\Omega_{Y/S}^{\bullet} )\end{equation}in $\Ch(\AR\Mod(O_{X/S}))$ on $Y\Strat(X/S)$. 
\end{rk}

\begin{rk}Let $X\to Y$ be a morphism over $S$. For every $q>0$ and every $O_Y$-module $M$, define  $K^{[q]}L(M):=\lim \cK^q\cdot\Gro(M)$, which is an $O_{X/S}$-submodule of $L(M)$ containing $K^q\cdot L(M)$. Taking limit in \eqref{p307}, one gets a morphism \begin{equation}\label{eq:p307WithL}J_{X/S}^q\cdot\cE \to K^{[q-\bullet]}L(E\otimes_{O_Y}\Omega_{Y/S}^{\bullet}).\end{equation}
	
	For every $(U,T)\in Y\Strat(X/S)$, choose a morphism $h:T\to Y$ over $S$ with $h|_U=g|_U$. As  $K_{n,(U,T)}$ is the ideal sheaf of the nilpotent thickening $U\hookrightarrow T\hookrightarrow T\times_Y\Delta_Y^n(Y^2)$ of schemes,  and $E_n:=h^*(P_{Y/S}^n\otimes_{O_Y}M )$ is a sheaf of module on $T\times_Y\Delta_Y^n(Y^2)$, one has \begin{equation}\label{eq-KfilonT}\begin{aligned}
		&K^{[q]}L(M)_{(U,T)}=\lim_{n\ge0}  K_{n,(U,T)}^q\cdot E_n\\
		\labelrel={use I^qM}&\lim_n
		\ker\left( E_n\to P_U^{q-1}(T\times_Y\Delta_Y^n(Y^2))\otimes_{O_{ T\times_Y\Delta_Y^n(Y^2)}}E_n \right)\\
		=&\lim_n
		\ker\left(h^*(P_{Y/S}^n\otimes_{O_Y}M )\to P_U^{q-1}(T\times_Y\Delta_Y^n(Y^2))\otimes_{O_Y}M\right),	\end{aligned}\end{equation}where \eqref{use I^qM} uses Remark \ref{rk:I^qM}.\end{rk}  
\begin{rk}\label{rk:I^qM}For a closed immersion $X\hookrightarrow Y$ of schemes, let $I\subset O_Y$ be the corresponding ideal sheaf. Let $q>0$ be an integer. Let $i:\Delta_X^{q-1}(Y)\to Y$ be the inclusion of the $(q-1)$-th infinitesimal neighborhood of $X$ in $Y$.
For every $O_Y$-module $M$, $I^q\cdot M$ is the kernel of the natural morphism $M\to M\otimes_{O_Y}P_X^{q-1}(Y)=i_*i^*M$.\end{rk} 
Let $X\hookrightarrow Y$ be an immersion of schemes over $S$. 	For every $i\ge0$, let $J_i\subset P_X^i(Y)$ be the ideal sheaf of the closed immersion $X\to \Delta_X^i(Y)$.
Let $J$ be the kernel of the morphism $P_X(Y)\to O_X$ induced by the inclusion $X\to \Delta_X(Y)$, which is an ideal of $P_X(Y)$, and an abelian sheaf on $X$. 
\begin{lm}\label{lm:V222}
\begin{enumerate}\item\label{it:CAResolution} Let $E$ be an $O_Y$-module. 
 For every integer $q\ge0$, let \[J^{[q]}E:= \lim_i(J_i^q\cdot(P_X^i(Y)\otimes_{O_Y}E)),\] which is a $P_X(Y)$-submodule of $\lim_i(P_X^i(Y)\otimes_{O_Y} E)$. Then there is a natural complex of abelian sheaves on $X$
	\[J^{[q]}E\to \CA_Y^{\bullet}(K^{[q]}L(E))\] which is homotopic to zero. In particular, for $q=0$, there is a natural resolution \[ J^{[0]}E\to \CA_Y^{\bullet}(L(E)).\]
	\item\label{it;CAResolutionCompatibleDifferential}  Let $u:E\to F$ be a differential operator of $O_Y$-modules. Let \[v:\lim_i(P_X^i(Y)\otimes E)\to \lim_i(P_X^i(Y)\otimes F)\] be the morphism induced by $u:E\to F$ as in \cite[II, Proposition 2.2.1]{berthelot2006cohomologie}. Then under the resolutions in Part \ref{it:CAResolution}, $v$ is compatible with $\CA_Y^{\bullet}(L(u)):\CA_Y^{\bullet}(L(E))\to \CA_Y^{\bullet}(L(F))$.\end{enumerate}
\end{lm}\begin{proof}\begin{enumerate}
	\item \begin{itemize}\item First, we prove the case with $q=0$. For every $i\ge0$, let $h:\Delta_X^i(Y^{v+1})\to Y$ be the projection to the last factor, which fits into a commutative diagram \begin{center}
		\begin{tikzcd}
			X \arrow[r] \arrow[d,equal] & \Delta_X^i(Y^{v+1}) \arrow[d,"h"] \\
			X \arrow[r, hook]           & Y.                            
		\end{tikzcd}
	\end{center}By \eqref{L(E)_T}, for every $v\ge0$ one has \[L(E)_{(X,\Delta_X^i(Y^{v+1}) )}=\lim_{n\ge0}h^*(P_{Y/S}^n\otimes_{O_Y}E)=\lim_{n\ge0}\left(P_X^i(Y^{v+1})\otimes_{O_Y} P_{Y/S}^n\otimes_{O_Y}E\right).\]It implies \begin{equation}\label{eq-CAL(E)}\begin{aligned}
			&\CA_Y^v(L(E)):=\lim_{i\ge0}\lim_{n\ge0}P_X^i(Y^{v+1})\otimes P_{Y/S}^n\otimes_{O_Y}E\\
			\labelrel={eq-usePkP1}&\lim_{i\ge0}\left(P_X^i(Y^{v+2})\otimes_{O_Y}E\right),\end{aligned}
	\end{equation} where \eqref{eq-usePkP1} uses the first isomorphism in Lemma \ref{lm:P(k)P(k')}. Under this identification, for every $0\le i\le v+1$, the coface morphism $\delta_i^{v+1}:\CA_Y^v(L(E))\to \CA_Y^{v+1}(L(E))$ becomes the limit of the projective system of morphisms \[\{(p_i^{v+2})^{\#}\otimes\Id_E:P_X^n(Y^{v+2})\otimes_{O_Y}E\to P_X^n(Y^{v+3})\otimes_{O_Y}E\}_{n\ge0}.\] 
	
	For every integer $v$, set \[\cF^v:=\begin{cases}
		\CA_Y^v(L(E)) & \text{ if }v\ge0,\\
J^{[0]}E &\text{ if }v=-1,\\
0& \text{ if }v<-1.	\end{cases}\] As part of the cochain complex associated with the cosimplicial object $\CA_Y^{\bullet}(L(E))\in \CoSimp(\Ab(X))$, for every $v\ge0$, the differential morphism $d^v:\cF^v\to \cF^{v+1}$ is the alternating sum of coface maps $\sum_{k=0}^{v+1}(-1)^k\delta_k^{v+1}$. Let $d^{-1}:\cF^{-1}\to \cF^0$ be the limit of the projective system of morphisms \[\{(p_0^1)^{\#}\otimes\Id_E:P_X^i(Y)\otimes_{O_Y} E\to P_X^i(Y^2)\otimes_{O_Y}E\}_{i\ge0}.\] Because \[p_0^1\circ p_0^2=p_0^1\circ p_1^2\colon Y^3_S\to Y,\]  one has \[d^0\circ d^{-1}=0\colon \cF^{-1}\to\cF^1.\]
Then $(\cF^{\bullet},d^{\bullet})$ is a cohain complex. 

We prove that $(\cF^{\bullet},d^{\bullet})$ is homotopy equivalent to zero. 
For every $v\ge-1$, let $h^v_E:\cF^{v+1}\to\cF^v$ be $(-1)^{v+1}$ times the limit of the projective system of morphisms \[\{(\iota_{v+1}^{v+1})^{\#}\otimes\Id_E:P_X^i(Y^{v+3})\otimes_{O_Y}E\to P_X^i(Y^{v+2})\otimes_{O_Y}E\}_i.\]
Because for every $0\le k\le v$, \[p_k^{v+2}\circ \iota_{v+1}^{v+1}=\iota_v^v\circ p_k^{v+1} \colon Y^{v+2}_S\to Y^{v+2}_S,\] one has \[h_E^v\circ \delta_k^{v+1}+\delta_k^v\circ h_E^{v-1}=0 \colon \cF^v\to\cF^v.\]
For every $v\ge-1$, the coincidence of morphisms \[p_{v+1}^{v+2}\circ\iota_{v+1}^{v+1}=\Id \colon Y^{v+2}_S\to Y^{v+2}_S\] implies \[(-1)^{v+1}h^v_E\circ \delta_{v+1}^{v+1}=\Id \colon \cF^v\to\cF^v.\] Therefore, for every $v\ge-1$, one has \begin{align*}&h^v_E\circ d^v+d^{v-1}\circ h^{v-1}_E=\sum_{k=0}^{v+1}(-1)^kh^v_E\circ \delta_k^{v+1}+\sum_{k=0}^v(-1)^k\delta_k^v\circ h_E^{v-1}\\
	=&(-1)^{v+1}h^v_E\circ \delta_{v+1}^{v+1}+\sum_{k=0}^v(-1)^k(h^v_E\circ \delta_k^{v+1}+  \delta_k^v\circ h_E^{v-1})=\Id_{\cF^v}.\end{align*} This proves the $q=0$ case.

	\item Now assume $q>0$. We compute an expression of $K^{[q]}L(E)$. For any $i,v\ge0$, the pair $(X,\Delta_X^i(Y^{v+1}))  $ is an object of $Y\Strat(X/S)$. Therefore, by \eqref{eq-KfilonT} one has
	\begin{align*}&\left(K^{[q]}L(E)\right)_{  \Delta_X^i(Y^{v+1})  }\\
		=&\lim_n
	\ker\left( P_X^i(Y^{v+1})\otimes_{O_Y}P_{Y/S}^n\otimes_{O_Y} E\to  P_X^{q-1}(  \Delta_X^i(Y^{v+1})\times_Y\Delta_Y^n(Y^2))\otimes_{O_Y}E   \right).\end{align*} Then one has
	\begin{equation}\label{CAYv(K^qL(E))}\begin{aligned}&\CA_Y^v(K^{[q]}L(E))=\lim_i\left(K^{[q]}L(E)\right)_{  \Delta_X^i(Y^{v+1})  }\\
			=&\lim_{i,n} \ker\left( P_X^i(Y^{v+1})\otimes_{O_Y}P_{Y/S}^n\otimes_{O_Y} E\to  P_X^{q-1}(  \Delta_X^i(Y^{v+1})\times_Y\Delta_Y^n(Y^2)   )\otimes_{O_Y}E  \right)\\
			=&\ker\left(  \lim_{i,n} \left(P_X^i(Y^{v+1})\otimes_{O_Y}P_{Y/S}^n\otimes_{O_Y} E\right)  \to \lim_{i,n} \left(P_X^{q-1}(  \Delta_X^i(Y^{v+1})\times_Y\Delta_Y^n(Y^2)   )\otimes_{O_Y}E\right)  \right)\\
			\labelrel={eq-usePkPk'}&\ker\left(\lim_i\left(P_X^i(Y^{v+2})\otimes_{O_Y}E\right)\to \lim_i\left(P_X^{q-1}(\Delta_X^i(Y^{v+2}))\otimes_{O_Y}E\right)\right)\\
			=&\lim_i\ker\left(P_X^i(Y^{v+2})\otimes_{O_Y}E\to P_X^{q-1}(\Delta_X^i(Y^{v+2}))\otimes_{O_Y}E\right).\end{aligned}\end{equation} 
	where \eqref{eq-usePkPk'} uses Lemma \ref{lm:P(k)P(k')}. 
	
	Similarly, one has  \begin{equation}\label{J^qE}J^{[q]}E:=\lim_i(J_i^q\cdot(P_X^i(Y)\otimes_{O_Y}E))=\lim_i\ker\left(P_X^i(Y)\otimes_{O_Y}E\to P_X^{q-1}(\Delta_X^i(Y))\otimes_{O_Y}E\right).\end{equation}Therefore, $d^{-1}:J^{[0]}E\to \CA_Y^0(L(E))$ restricts to a morphism $J^{[q]}E\to \CA_Y^0(K^{[q]}L(E))$. Hence, $J^{[q]}E\to \CA_Y^{\bullet}(K^{[q]}L(E))$ is a subcomplex of $\cF^{\bullet}$.
	
	We check that the homotopy $(h^v_E)_{v\in \Z}$ of $\cF^{\bullet}$ restricts to a homotopy of this subcomplex. The immersion $\iota_{v+1}^{v+1}:Y^{v+2}_S\to Y^{v+3}_S$ over $S$  induces a commutative diagram \begin{center}
		\begin{tikzcd}
			\Delta_X^{q-1}(\Delta_X^i(Y^{v+2})) \arrow[r, hook] \arrow[d] & \Delta_X^i(Y^{v+2}) \arrow[d] \\
			\Delta_X^{q-1}(\Delta_X^i(Y^{v+3})) \arrow[r, hook]           & \Delta_X^i(Y^{v+3})          
		\end{tikzcd}
	\end{center} of schemes over $Y$, and hence a commutative diagram \begin{center}
		\begin{tikzcd}
			P_X^i(Y^{v+3}) \arrow[d, "(-1)^{v+1}h^v_{O_Y}"] \arrow[r] & P_X^{q-1}(\Delta_X^i(Y^{v+3})) \arrow[d] \\
			P_X^i(Y^{v+2}) \arrow[r]                            & P_X^{q-1}(\Delta_X^i(Y^{v+2}))          
		\end{tikzcd}
	\end{center}of $O_Y$-algebras. Therefore, \[P_X^i(Y^{v+3})\otimes_{O_Y}E\to P_X^i(Y^{v+2})\otimes_{O_Y}E\] restricts to a morphism \begin{align*}&\ker(P_X^i(Y^{v+3})\otimes_{O_Y}E\to P_X^{q-1}(\Delta_X^i(Y^{v+3}))\otimes_{O_Y}E)\\
	\to &\ker(	P_X^i(Y^{v+2})\otimes_{O_Y}E\to P_X^{q-1}(\Delta_X^i(Y^{v+2}))   \otimes_{O_Y}E).\end{align*} From \eqref{CAYv(K^qL(E))} and \eqref{J^qE}, passing to limits, $h_E^v:\cF^{v+1}\to \cF^v$ restricts to a morphism \[\CA_Y^{v+1}(K^{[q]}L(E))\to \CA_Y^v(K^{[q]}L(E))\] (when $v\ge0$) and $ \CA_Y^0(K^{[q]}L(E))\to J^{[q]}E$ (when $v=-1$).
\end{itemize}	\item	The proof is similar to that of \cite[V, Proposition 2.2.2 ii)]{berthelot2006cohomologie}.\qedhere\end{enumerate}
\end{proof}\begin{lm}\label{lm:P(k)P(k')}
Let $X\to Y$ be an immersion of schemes over $S$. Let $E$ be an $O_Y$-module. Then for any integers $k,k'\ge0$, there is a canonical isomorphism \[\lim_{i,j\ge0} \left(  P_X^i(Y^{k+1})\otimes_{O_Y}P_Y^j(Y^{k'+1})\otimes_{O_Y}E  \right)  \iso \lim_n(P_X^n(Y^{k+k'+1})\otimes_{O_Y}E) \] of $O_Y$-modules. For every integer $q\ge0$, there is a canonical isomorphism \begin{equation*}
	\lim_{i,j\ge0}\left(P_X^q(  \Delta_X^i(Y^{k+1}) \times_Y\Delta_Y^j(Y^{k'+1})   )\otimes_{O_Y}E\right)\iso \lim_n\left(P_X^q(\Delta_X^n(Y^{k+k'+1}))\otimes_{O_Y}E\right)\end{equation*}of $O_Y$-modules.
\end{lm}\begin{proof}
For an inverse system, taking cofinal inverse subsystems does not change limits. For every integer $n\ge0$, the projection $Y^{k+k'+1}_S\to Y^{k+1}_S$ to the first $k+1$ factors induces a morphism $\Delta_X^n(Y^{k+k'+1})\to \Delta_X^n(Y^{k+1})$ of schemes over $Y$. Similarly, the projection $Y^{k+k'+1}_S\to Y^{k'+1}_S$ to the last $k'+1$ factors induces a morphism $\Delta_X^n(Y^{k+k'+1})\to \Delta_Y^n(Y^{k'+1})$. Thus, one gets a morphism \[\Delta_X^n(Y^{k+k'+1})\to \Delta_X^n(Y^{k+1})\times_Y\Delta_Y^n(Y^{k'+1})\] of schemes over $Y$. It restricts to a morphism \[\Delta_X^q(\Delta_X^n(Y^{k+k'+1}))\to \Delta_X^q\left( \Delta_X^n(Y^{k+1})\times_Y\Delta_Y^n(Y^{k'+1})\right).\]
They	 induce 
morphisms \begin{gather*}P_X^n(Y^{k+1})\otimes_{O_Y}P_Y^n(Y^{k'+1})\to P_X^n(Y^{k+k'+1}),\\
	P_X^q\left( \Delta_X^n(Y^{k+1})\times_Y\Delta_Y^n(Y^{k'+1})\right)\to P_X^q(\Delta_X^n(Y^{k+k'+1}))
\end{gather*} of $O_Y$-algebras. Thus, one has morphisms \begin{gather}\lim_{n\ge0}   \left(P_X^n(Y^{k+1})\otimes_{O_Y}P_Y^n(Y^{k'+1})\otimes_{O_Y}E\right) \to \lim_{n\ge0} \left(P_X^n(Y^{k+k'+1})\otimes_{O_Y}E\right),\label{eq:PPtoP}\\
	\lim_n\left(P_X^q\left( \Delta_X^n(Y^{k+1})\times_Y\Delta_Y^n(Y^{k'+1})\right)\otimes_{O_Y}E\right)\to \lim_n\left(P_X^q(\Delta_X^n(Y^{k+k'+1}))\otimes_{O_Y}E\right)\label{DDtoD}
\end{gather} of $O_Y$-modules. 

Conversely, for any integers $i,j\ge0$, as $Y\to \Delta_Y^j(Y^{k'+1})$ is a thickening of order $\le j$, so is its base change $\Delta_X^i(Y^{k+1})\to \Delta_X^i(Y^{k+1})\times_Y\Delta_Y^j(Y^{k'+1})$. As $X\to \Delta_X^i(Y^{k+1})$ is a thickening of order $\le i$, the composition\[X\to \Delta_X^i(Y^{k+1})\to \Delta_X^i(Y^{k+1})\times_Y\Delta_Y^j(Y^{k'+1})\] is a thickening of order $\le i+j$. The inclusions $\Delta_X^i(Y^{k+1})\to Y^{k+1}_S$ and $\Delta_Y^j(Y^{k'+1})\to Y^{k'+1}_S$ induce a morphism  \[\Delta_X^i(Y^{k+1})\times_Y\Delta_Y^j(Y^{k'+1})\to Y^{k+k'+1}_S\]  fitting into a solid commutative diagram \begin{center}
	\begin{tikzcd}
		X \arrow[rr, hook] \arrow[d,equal] &                                            & \Delta_X^i(Y^{k+1})\times_Y\Delta_Y^j(Y^{k'+1}) \arrow[d] \arrow[ld, dashed] \\
		X \arrow[r, hook]            & \Delta^{i+j}_X(Y^{k+k'+1}) \arrow[r, hook] & Y^{k+k'+1}_S.                                                                
	\end{tikzcd}
\end{center}  

The diagram induces a morphism \[\Delta_X^i(Y^{k+1})\times_Y\Delta_Y^j(Y^{k'+1})\to\Delta^{i+j}_X(Y^{k+k'+1}) \] of schemes. It restricts to a morphism \[\Delta_X^q\left(\Delta_X^i(Y^{k+1})\times_Y\Delta_Y^j(Y^{k'+1})\right)\to \Delta_X^q(\Delta^{i+j}_X(Y^{k+k'+1})).\]  They correspond to  morphisms \begin{gather*}
	P^{i+j}_X(Y^{k+k'+1}) \to P_X^i(Y^{k+1})\otimes_{O_Y}P_Y^j(Y^{k'+1}),\\  
	P_X^q(\Delta^{i+j}_X(Y^{k+k'+1})) \to P_X^q\left(\Delta_X^i(Y^{k+1})\times_Y\Delta_Y^j(Y^{k'+1})\right).
\end{gather*}  of $O_Y$-algebras. Thus, one has  morphisms\begin{gather}\lim_{i,j\ge0} \left(P^{i+j}_X(Y^{k+k'+1}) \otimes_{O_Y}E\right)  \to
	\lim_{i,j\ge0} \left(  P_X^i(Y^{k+1})\otimes_{O_Y}P_Y^j(Y^{k'+1})\otimes_{O_Y}E  \right) ,\label{eq:PtoPP} \\
	\lim_{i,j}\left(P_X^q(\Delta^{i+j}_X(Y^{k+k'+1}))\otimes_{O_Y} E\right)\to	\lim_{i,j}\left(P_X^q\left(\Delta_X^i(Y^{k+1})\times_Y\Delta_Y^j(Y^{k'+1})\right)\otimes_{O_Y} E\right).\label{DtoDD}
\end{gather} By universal properties, \eqref{eq:PPtoP} and \eqref{eq:PtoPP} are inverse to each other, and so are \eqref{DDtoD} and \eqref{DtoDD}.
\end{proof}%
\section{Comparison of infinitesimal cohomology and Hartshorne's de Rham cohomology}Let $X\to Y$ be an immersion of schemes over a scheme $S$. Let $E$ be an $O_Y$-module with a stratification $\epsilon$ relative to $S$. We prove a comparison isomorphism between  the de Rham cohomology with coefficients in $E$ and the infinitesimal cohomology of the  crystal $\cE$ corresponding to $(E,\epsilon)$. In particular, for $E=O_Y$ equipped with the natural stratification, the result reduces to a comparison isomorphism of $H^i_{\inf}(X/S)$ and Hartshorne's de Rham cohomology $H^i_{\DR}(X/S)$.
\subsection{Comparison isomorphism}
For every $n\ge0$,  $(E,\epsilon)$ together with the stratification of the Artin-Rees system $\{P^i_X(Y)\}_{i\ge0}$  induces a complex \begin{equation}\label{P E Omega} P_X^n(Y)\otimes_{O_Y}E\to P_X^{n-1}(Y)\otimes_{O_Y}E\otimes_{O_Y}\Omega_{Y/S}^1\to P_X^{n-2}(Y)\otimes_{O_Y}E\otimes_{O_Y}\Omega_{Y/S}^2\to\dots\end{equation}
 They fit to an object $(  P_X^{\bullet}(Y)\otimes_{O_Y}E\otimes_{O_Y}\Omega_{Y/S}^{\bullet}   )_{n\ge0}$  of $\Ch^{\ge0}(\Mod(X,O_S)^{\N})$. Let \[E\hat{\otimes}\Omega_D^{\bullet} \in \Ch^{\ge0}(\Mod(X,O_S))\] be the termwise limit complex, whose $k$-th term is \[E\hat{\otimes} \Omega_D^k:=\lim_n\left(P_X^n(Y)\otimes_{O_Y}E\otimes_{O_Y}\Omega_{Y/S}^k\right).\]

We introduce a filtration on $E\hat{\otimes}\Omega_D^{\bullet}$. For any integers $q>k\ge0$, the differential \[P_X^{n-k}(Y)\otimes_{O_Y}E\otimes_{O_Y}\Omega_{Y/S}^k\to P_X^{n-k-1}(Y)\otimes_{O_Y}E\otimes_{O_Y}\Omega_{Y/S}^{k+1}\] in the complex \eqref{P E Omega} 
restricts to a morphism \[J_{n-k}^{q-k}\cdot(P_X^{n-k}(Y)\otimes_{O_Y}E\otimes_{O_Y}\Omega_{Y/S}^k)\to J_{n-k-1}^{q-k-1}\cdot(P_X^{n-k-1}(Y)\otimes_{O_Y}E\otimes_{O_Y}\Omega_{Y/S}^{k+1}).\]
Thus, one gets a subcomplex \[F^q(E\hat{\otimes}\Omega_D^{\bullet}) \subset E\hat{\otimes}\Omega_D^{\bullet},\] whose $k$-th term is \begin{equation}\label{Fq k-term}J^{[q-k]}(E\otimes_{O_Y}\Omega_{Y/S}^k):=\lim_i\left(J_i^{q-k}\cdot(P_X^i(Y)\otimes_{O_Y}E\otimes_{O_Y}\Omega_{Y/S}^k)\right).\end{equation}\begin{rk}\label{compare Bhatt-Hartshorne}In Lemma \ref{lm:V222},
	assume that $Y$ is locally Noetherian, $X\to Y$ is a closed immersion, and  $E$ is a coherent $O_Y$-module. Then by \cite[Proposition 10.8.8 (ii)]{EGA1springer}, the canonical morphism $P_X(Y)\otimes_{O_Y}E\to J^{[0]}E$ is an isomorphism. Suppose further that $Y\to S$ is locally of finite type. Then from \cite[Proposition 16.3.9]{EGAIV4}, $\Omega_{Y/S}^1$ is a coherent $O_Y$-module. Therefore,  $P_X(Y)\otimes_{O_Y}E\otimes_{O_Y}\Omega_{Y/S}^k\iso E\hat{\otimes}\Omega_D^k$ is also an isomorphism.

\end{rk}

\begin{thm}\label{thm:V232}Let $i:X\hookrightarrow Y$ be an immersion over a scheme $S$.
Let $E$ be a \emph{quasi-coherent} $O_Y$-module with a stratification $\epsilon$ relative to $S$. Let $\cE$ be the crystal in $O_{X/S}$-modules  on $Y\Strat(X/S)$ induced by $(E,\epsilon)$ via \eqref{strat-crystal}. \begin{enumerate}
	\item\label{inf vs dR} Then for every $q\ge0$, there is a canonical morphism \begin{equation}\label{eq:V232}
		Ru'_{X/S*}(J^q_{X/S}\cdot\cE)\to F^q(E\hat{\otimes}\Omega_D^{\bullet})
	\end{equation} in $D^+(X,O_S)$. It induces a morphism \[R\Gamma((X/S)_{Y\Strat},J^q_{X/S}\cdot\cE)\to R\Gamma(X,F^q(E\hat{\otimes}\Omega_D^{\bullet}))\] in $D^+(O_S(S))$. 
	\item\label{inf=dR} Assume further that $X$ is a scheme over $\Q$, and $Y\to S$ is smooth. Then the morphisms in Part \ref{inf vs dR} are  isomorphisms, and one can write  $Ru_{X/S}$ for $Ru'_{X/S*}$, and $R\Gamma((X/S)_{\inf},-)$ for $R\Gamma((X/S)_{Y\Strat},-)$. \end{enumerate}
\end{thm}
\begin{proof}\begin{enumerate}
	\item From \cite[IV, Proposition 1.1.3]{berthelot2006cohomologie}, as $E$ is quasi-coherent over $O_Y$, $\cE$ is a quasi-coherent  $O_{X/S}$-module. Then  
	for every $v\ge0$, the inverse system $(  (J^q_{X/S}\cdot \cE)_{(X,\Delta_X^i(Y^{v+1}))}   )_{i\ge0}$ satisfies Condition (*). By Fact \ref{ft:0bks}, it  has vanishing $R^q\lim_i$ for all $q>0$. Hence by  Lemma \ref{lm:V1.2.5}, there is a canonical isomorphism \begin{equation}\label{u*JqE CAJqE}
		Ru'_{X/S*}(J^q_{X/S}\cdot \cE)\cong \CA_Y^*(J^q_{X/S}\cdot \cE)
	\end{equation} in $D^+(X,u'_{X/S*}O_{X/S})$. Moreover, \begin{equation}\label{CA(JqE) Rlim}\CA_Y^v(J^q_{X/S}\cdot \cE)\iso  R\lim_i (J^q_{X/S}\cdot \cE)_{\Delta_X^i(Y^{v+1})}\end{equation} is an isomorphism.

By Lemma \ref{lm:V222} \ref{it:CAResolution}, for any $q,k\ge0$, there is a quasi-isomorphism \begin{equation}\label{eqJfilCA}J^{[q-k]}(E\otimes_{O_Y}\Omega_{Y/S}^k)\to \CA_Y^*(K^{[q-k]}L(E\otimes_{O_Y}\Omega_{Y/S}^k)).\end{equation}In particular, there is a quasi-isomorphism \begin{equation}\label{eq:q=k308}J^{[0]} (E\otimes_{O_Y}\Omega_{Y/S}^k)\to \CA_Y^*(L(E\otimes_{O_Y}\Omega_{Y/S}^k)).\end{equation}
From Lemma \ref{lm:V222} \ref{it;CAResolutionCompatibleDifferential}, the morphisms \eqref{eq:q=k308} for variable $k$ form a quasi-isomorphism of complexes $J^{[0]} (E\otimes_{O_Y}\Omega_{Y/S}^{\bullet})\to \CA_Y^*(L(E\otimes_{O_Y}\Omega_{Y/S}^{\bullet}))$, which by \eqref{eqJfilCA} restricts to a quasi-isomorphism of subcomplexes
\begin{equation}\label{eq:V235}F^q(E\hat{\otimes}\Omega_D^{\bullet})\to \CA_Y^*(K^{[q-\bullet]}L(E\otimes_{O_Y}\Omega_{Y/S}^{\bullet})).\end{equation}
The functor $\CA_Y^*$ turn \eqref{eq:p307WithL} to a morphism of cosimplicial objects $\CA_Y^*(J^q_{X/S}\cdot \cE)\to  \CA_Y^*(K^{[q-\bullet]}L(E\otimes_{O_Y}\Omega_{Y/S}^\bullet))$. Together with \eqref{u*JqE CAJqE} and \eqref{eq:V235},  one gets a morphism in the form of \eqref{eq:V232}.

\item It remains to prove that for every fixed $v\ge0$, \eqref{eq:p307WithL} induces a resolution $\CA_Y^v(J^q_{X/S}\cdot \cE)\to  \CA_Y^v(K^{[q-\bullet]}L(E\otimes_{O_Y}\Omega_{Y/S}^\bullet))$ of sheaves on $X$.

For an object $(U,T)\in Y\Strat(X/S)$, choose a morphism $h:T\to Y$ with $h|_U=i|_U$ as morphisms $U\to Y$. Recall that for every $n\ge0$, the $k$-th term of  the $n$-th level complex of $(F^q\Gro(E\otimes\Omega_{Y/S}^{\bullet}))_T$ is \[K^{q-k}_{n,T}\cdot h^*(P^n_{Y/S}\otimes_{O_Y}E\otimes_{O_Y}\Omega_{Y/S}^k).\]
For any $i\ge0$, we construct a complex $\mathscr{K}_i^{\bullet}\in \Ch^{\ge0}(P_X^i(Y^{v+1}))$ as follows. The last projection $Y^{v+1}_S\to Y$ restricts to a morphism $h_i:\Delta_X^i(Y^{v+1})\to Y$. For every $k\ge0$, let \[\mathscr{K}_i^k:=K^{q-k}_{i-k,\Delta_X^i(Y^{v+1})}\cdot h_i^*(P^{i-k}_{Y/S}\otimes_{O_Y}E\otimes_{O_Y}\Omega_{Y/S}^k)\] be the $k$-th term of the $(i-k)$-th level complex of $(F^q\Gro(E\otimes_{O_Y}\Omega_{Y/S}^{\bullet}))_{\Delta_X^i(Y^{v+1})}$. 
By \cite[II, Proposition 2.2.1]{berthelot2006cohomologie},  $(E,\epsilon)$ turns the differential operator $d:\Omega_{Y/S}^k\to \Omega_{Y/S}^{k+1}$ to another differential operator $E\otimes_{O_Y}\Omega_{Y/S}^k\to E\otimes_{O_Y}\Omega_{Y/S}^{k+1}$ of $O_Y$-modules. Applying the formalization functor $Q^0$, one gets an $O_Y$-linear morphism \[P^{i-k}_{Y/S}\otimes_{O_Y}E\otimes_{O_Y}\Omega_{Y/S}^k\to P^{i-k-1}_{Y/S}\otimes_{O_Y}E\otimes_{O_Y}\Omega_{Y/S}^{k+1}.\]It induces a $P_X^i(Y^{v+1})$-linear morphism $d^k:\mathscr{K}_i^k\to \mathscr{K}_i^{k+1}$.

 By Remark \ref{rk:linearization smooth whole Inf}, as $Y$ is quasi-smooth over $S$, $\cE$ is a crystal on $\Inf(X/S)$. By the proof of Theorem \ref{thm:filt Poincare} applied to the object $(X,\Delta_X^i(Y^{v+1}))\in \Inf(X/S)$, as $Y$ is smooth over $S$ and  $X$ is over $\Q$, 
evaluating \eqref{p307} at $(X,\Delta_X^i(Y^{v+1}))\in Y\Strat(X/S)$ induces a resolution \begin{equation}\label{Gro resolution}
		(J^q_{X/S}\cdot \cE)_{\Delta_X^i(Y^{v+1})}\to \mathscr{K}_i^{\bullet}
	\end{equation} in $\Ch^{\ge0}(P_X^i(Y^{v+1}))$. For variable $i\ge0$, the morphisms \eqref{Gro resolution} fit to a morphism of inverse systems in $\Ch^{\ge0}(\Ab(X))$. Therefore, there is a canonical isomorphism 
\begin{equation}\label{JqE Gro}R\lim_i (J^q_{X/S}\cdot \cE)_{\Delta_X^i(Y^{v+1})}\iso R\lim_i\mathscr{K}_i^{\bullet}\end{equation}in $D^+(X,P_X(Y^{v+1}))$.
	By Lemma \ref{lm:K^qh^*(P^n@E)}, for every $k\ge0$, the inverse system $(\mathscr{K}_i^k)_{i\ge0}$ satisfies Condition (*), so it is right acyclic for the functor $\lim$. Then by Leray's acyclicity lemma (see, e.g., \cite[\href{https://stacks.math.columbia.edu/tag/015E}{Tag 015E}]{stacks-project}),  
	the termwise limit complex $\lim_i\mathscr{K}_i^{\bullet}$ represents $R\lim_i\mathscr{K}_i^{\bullet}$.

	For every $k\ge0$, one has \begin{align*}
			&\lim_i\mathscr{K}_i^k=\lim_iK_{i-k,\Delta_X^i(Y^{v+1})}^{q-k}\cdot h_i^*(P_{Y/S}^{i-k}\otimes_{O_Y}E\otimes \Omega_{Y/S}^k)\\
			=&\lim_{i,n}K_{n-k,\Delta_X^i(Y^{v+1})}^{q-k}\cdot h_i^*(P_{Y/S}^{n-k}\otimes_{O_Y}E\otimes \Omega_{Y/S}^k)\\
			=:&\CA_Y^v(K^{[q-k]}L(E\otimes_{O_Y}\Omega_{Y/S}^k)).\end{align*}
		By construction, the identifications for variable $k\ge0$ induce an isomorphism of complexes $\lim_i\mathscr{K}_i^{\bullet}\cong \CA_Y^v(K^{[q-\bullet]}L(E\otimes_{O_Y}\Omega_{Y/S}^{\bullet}))$. Together with \eqref{CA(JqE) Rlim} and \eqref{JqE Gro}, it implies the result.\qedhere

\end{enumerate}\end{proof} 

\begin{lm}\label{lm:K^qh^*(P^n@E)}Let $X\to Y$ be an immersion of schemes over a scheme $S$.
Let $E$ be a quasi-coherent $O_Y$-module. Fix integers $k,v\ge0$. For every $i\ge k$, let $K_i:=K_{i-k,(X,\Delta_X^i(Y^{v+1}))}$ be the ideal sheaf of the closed immersion $X\hookrightarrow \Delta_X^i(Y^{v+1})\times_Y\Delta_Y^{i-k}(Y^2)$. Then for every $q\ge0$, the inverse system \[\{K_i^q\cdot(  P_X^i(Y^{v+1})\otimes_{O_Y}P^{i-k}_{Y/S}\otimes_{O_Y}E  )\}_{i\ge k}\] in $\Ab(X)$ satisfies Condition (*).
\end{lm}\begin{proof}
Write $(F_i)_{i\ge k}$ for this system. As $E$ is quasi-coherent, every $F_i$ is a quasi-coherent sheaf on $\Delta_X^i(Y^{v+1})\times_Y\Delta_Y^{i-k}(Y^2)$. For every affine open subset $U$ of $X$, the open subscheme of $\Delta_X^i(Y^{v+1})\times_Y\Delta_Y^{i-k}(Y^2)$ with underlying set $U$ is a thickening of the scheme $U$. Then by \cite[\href{https://stacks.math.columbia.edu/tag/06AD}{Tag 06AD}]{stacks-project}, it is also affine. Therefore, by \cite[\href{https://stacks.math.columbia.edu/tag/01XB}{Tag 01XB}]{stacks-project}, for every $j>0$, one has $H^j(U,F_i)=0$.

Assume further that there is an affine open subset $V$ of $Y$ containing the image of $U$ under $X\to Y$. We prove that $\Gamma(U,F_{i+1})\to \Gamma(U,F_i)$ is surjective. As $U$ and $V$ are affine, one has  \begin{gather*}\Gamma(U,K_i)=\ker\left(\Gamma(U,P_X^i(Y^{v+1}))\otimes_{O_Y(V)}\Gamma(V,P^{i-k}_{Y/S})\to O_X(U)\right),\\
	\Gamma(U,F_i)=\Gamma(U,K_i)^q\cdot \left(\Gamma(U,P_X^i(Y^{v+1}))\otimes_{O_Y(V)}\Gamma(V,P^{i-k}_{Y/S})\otimes_{O_Y(V)}\Gamma(V,E)\right).\end{gather*}
Since both \[\Gamma(U,P_X^{i+1}(Y^{v+1}))\to\Gamma(U,P_X^i(Y^{v+1})),\quad \Gamma(V,P^{i-k+1}_{Y/S})\to\Gamma(V,P^{i-k}_{Y/S})\] are surjective, so is $\Gamma(U,K_{i+1})\to\Gamma(U,K_i)$. The surjectivity of  $\Gamma(U,F_{i+1})\to \Gamma(U,F_i)$ follows.
\end{proof}
We give an infinitesimal interpretation of the Hodge filtration for smooth morphisms.
\begin{df}
	Let $X\to S$ be a morphism of schemes. Let $M$ be an $O_{X/S}$-module on $\Inf(X/S)$. For any $q,i\ge0$, let \[F^qH^i_{\inf}(X/S,M):=  \im\left( H^i_{\inf}(X/S,J_{X/S}^qM)\to H^i_{\inf}(X/S,M)\right).\] The decreasing filtration $F^{\bullet}H^i_{\inf}(X/S,M)$ on $H^i_{\inf}(X/S,M)$ is called the \emph{infinitesimal filtration}.
\end{df}
\begin{cor}\label{cor:inf fil Hodge fil}
	Let $X\to S$ be a morphism of schemes. Then for every $q\ge0$, there is a canonical morphism \begin{equation}\label{J^q Omega}Ru_{X/S*}J_{X/S}^q\to \sigma_{\ge q}\Omega_{X/S}^{\bullet}\end{equation}in $D^+(X,O_S)$, which induces a morphism $F^qH^*_{\inf}(X/S)\to F^qH^*_{\dR}(X/S)$. When $q=0$, \eqref{J^q Omega} becomes	\begin{equation*}
		Ru_{X/S*}O_{X/S}\to \Omega_{X/S}^{\bullet}
	\end{equation*} and induces a  morphism \begin{equation}\label{eq-V2.3.16}
		R\Gamma_{\inf}(X/S)\to R\Gamma_{\dR}(X/S).
	\end{equation}
	If $X$ is a scheme over $\Q$ and if  $X\to S$ is smooth, then the four morphisms are  isomorphisms. 
\end{cor}\begin{proof}Let $X\Strat(X/S)$ be the stratifying topos for $\id:X\to X$ over $S$. Let $J'_{X/S}:=j^{-1}J_{X/S}$, which is a sheaf on $X\Strat(X/S)$. Since \eqref{Strat to inf} is a morphism of ringed topoi, there is a canonical morphism \[Ru_{X/S*}J_{X/S}^q\to Ru'_{X/S*}J'^q_{X/S}.\]From \eqref{Fq k-term}, one has $F^q(\Omega_D^{\bullet})=\sigma_{\ge q}\Omega_{X/S}^{\bullet}$.
	Then by Theorem \ref{thm:V232}, there is a canonical morphism \[Ru'_{X/S*}J'^q_{X/S}\to \sigma_{\ge q}\Omega_{X/S}^{\bullet}.\]By composition, one gets  \eqref{J^q Omega}, which is an isomorphism when $X$ is a scheme over $\Q$ and $X\to S$ is smooth.
\end{proof}\subsection{Hartshorne's de Rham cohomology}
We discuss the comparison between the infinitesimal cohomology and Hartshorne's  algebraic de Rham cohomology.

Let $f:X\to S$	be a finite type morphism of Noetherian schemes over $\Q$. Let $X\hookrightarrow Y$ be a closed immersion with $Y$ smooth over $S$. Let $E$ be $O_Y$ with the natural stratification. Then $\Omega_D^{\bullet}:=O_Y\hat{\otimes}\Omega_D^{\bullet}$ represents  Hartshorne’s algebraic de Rham complex $\Omega_{X/S}^H\in D(X,O_S)$ (see also \cite[Construction 4.25, Remarks 4.8 and 4.28]{bhatt12completions}). Therefore,  Theorem \ref{thm:Hinf=HDR} follows from the $q=0$ case of Theorem \ref{thm:V232} \ref{inf=dR}.
\begin{rk}\label{H_inf=H_DR} We deduce the finiteness and Künneth's formula for  infinitesimal cohomology. 
	Let $k$ be a field of characteristic $0$. Let $X$ be a scheme of finite type over $k$ which is embeddable, i.e., there is a  closed immersion $X\to Y$ of schemes over $k$ with 
 $Y$ smooth over $k$.
Hartshorne \cite[p.24]{hartshorne75rham}  defines  $H^q_{\DR}(X/k):=H^q(X,\Omega_D^{\bullet})$. From Theorem \ref{thm:V232} \ref{inf=dR}, there is a canonical isomorphism $Ru_{X/k*}O_{X/k}\cong \Omega_D^{\bullet}$. So	up to isomorphism in $D^+(X,k)$, $\Omega_D^{\bullet}:=\hat{\Omega}_{Y/k}^{\bullet}$ depends only on $X$ and is independent of the choice of the embedding $X\hookrightarrow Y$. This gives a canonical isomorphism \[H^q_{\inf}(X/k)\cong H^q_{\DR}(X/k).\]
Thus, one recovers \cite[II, Theorem 1.4]{hartshorne75rham} that Hartshorne's de Ram cohomology is independent of the embedding chosen.

Hartshorne \cite[Remark, p.28]{hartshorne75rham} sketches how to define $H^q_{\DR}(Z/k)$ for a (possibly non-embeddable) scheme $Z$ of finite type over $k$, which is still canonically isomorphic to $H^q_{\inf}(Z/k)$. One can extend the finiteness result \cite[II, Theorem 6.1]{hartshorne75rham} to $H^q_{\DR}(Z/k)$, then concludes that $H^q_{\inf}(Z/k)$ is a finite dimensional $k$-vector space.

Based on Geisser's result, Huber and Jörder \cite[Remark 7.5]{huber14differential} interpret $H^q_{\DR}(Z/k)$ in the h-topology when $Z$ is moreover separated over $k$. Then from \cite[Proposition 7.29]{huber14differential}, given two schemes $Z$ and $Z'$ separated of finite type over $k$, for every $n\ge0$ the Künneth formula holds \[H^n_{\inf}(Z\times_k Z'/k)=\oplus_{a+b=n}\left(H^a_{\inf}(Z/k)\otimes_kH^b_{\inf}(Z'/k)\right).\]  \end{rk}For a morphism of schemes $f:X\to S$, let $f_{X/S}$ be the morphism of topoi $(X/S)_{\inf}\overset{u_{X/S}}{\to}X_{\Zar}\overset{f_{\Zar,*}}{\to}S_{\Zar}$. 
\begin{rk}\label{rk:R_DR}In Theorem \ref{thm:V232} \ref{inf=dR}, assume further that $f:X\to S$ is a finite type morphism of Noetherian schemes,  and that $i:X\to Y$ is a closed immersion. Let $E$ be $O_Y$ with the natural stratification. Then $\Omega_D^{\bullet}=\hat{\Omega}_{Y/S}^{\bullet}$ is the formal completion of the de Rham complex $\Omega_{Y/S}^{\bullet}$ along $X$. For $q\ge0$, Hartshorne \cite[p.74]{hartshorne75rham} defines the $q$-th \emph{relative algebraic de Rham cohomology} of $X$ over $S$ as $R^q_{\DR}f_*(X):=R^qf_*\Omega_D^{\bullet}$, which is an $O_S$-module. 
	In particular, there is a canonical isomorphism \begin{equation}\label{eq:RfOX/S=relDR}R^qf_{X/S*}O_{X/S}\iso R^q_{\DR}f_*(X).\end{equation} They are the sheafification of the presheaf $U\mapsto H^q_{\inf}(X\times_SU/U)$ on $S$. The definition of $R^q_{\DR}f_*(X)$ and the isomorphism \eqref{eq:RfOX/S=relDR} can be extended to the case where $f:X\to S$ cannot be embedded into a scheme $Y$ smooth over $S$. \end{rk}

\begin{rk}\label{f*OX/S finite bch}Let $k$ be a field of characteristic $0$, $X$ and $S$ be reduced schemes of
	finite type of over $k$.  Let $f:X\to S$ be a morphism over $k$.  
	Then by Remark \ref{rk:R_DR} and \cite[III, Theorem 5.1]{hartshorne75rham}, there is an open dense subset $U$ of $S$, such that for every integer $i\ge0$, $R^if_{X/S*}O_{X/S}$ is finite locally free on $U$. In this context, Hartshorne \cite[III, Proposition 5.2]{hartshorne75rham} establishes a flat base change theorem. 	Combined with Remark \ref{rk:R_DR}, it implies the following. If further $S$ is irreducible with generic point $\eta$, then for every $q\ge0$, the natural morphism \[(R^qf_{X/S*}O_{X/S})\otimes_{O_S}k(S)\to H^q_{\inf}(X_{\eta}/k(S))\] is an isomorphism. In particular, the natural morphism $\colim_VH^q_{\inf}(X\times_SV/V)\to H^q_{\inf}(X_{\eta}/k(S))$ is an isomorphism, where $V$ runs through nonempty open subsets of $S$.\end{rk}
\subsection{Gauss-Manin connection on relative infinitesimal cohomology}\label{sec:GMconnection} The results in Section \ref{sec:GMconnection} are not needed in other parts of the paper. It is included for completeness. 	Let $k$ be a field of characteristic $0$. Let $Y$ be a scheme smooth of finite type over $k$. Let $f:X\to Y$ be an \emph{embeddable} morphism over $k$,  i.e., a morphism of finite type that is the composition of a closed immersion $X\hookrightarrow V$ and a smooth morphism $V\to Y$.
		Hartshorne \cite[p.75]{hartshorne75rham} defines the Gauss-Manin connection on $R^i_{\DR}f_*X$. Using Remark \ref{rk:R_DR}, we generalize his construction in terms of infinitesimal cohomology to allow the non-embeddable case (Corollary \ref{cor:KatzOda} \ref{it:GMcxn}). 
		
		For a commutative ring $A$, let $\cD(A)$ be the derived $\infty$-category of the abelian category $\Mod(A)$ of $A$-modules. Let $\DF(A):=\Fun(\N^{\op},\cD(A))$ be the filtered derived $\infty$-category. For every integer $i\ge0$, let $\st_i;\cD(A)\to \DF(A)$ be the $i$-th step sequence functor. Concretely, for every $C\in \cD(A)$ and every $j\ge0$, one has \[\st(C)_j=\begin{cases}
			C,& 0\le j\le i,\\
			0,& \text{otherwise}.
		\end{cases}\]
		For a morphism $A\to B$ of rings, let $\dR_{B/A}$ be the derived de Rham complex of $B$ over $A$. Let $\hatdR_{B/A}$ be the Hodge-completed derived de Rham complex. Both are naturally objects of $\CAlg(\cD(A))$. For a morphism $f:X\to Y$ of schemes, let $\cD(X,O_Y)$ be the derived $\infty$-category of the abelian category $\Mod(X,f^{-1}O_Y)$.
	Set $\dR_{X/Y}:=\dR_{O_X/f^{-1}O_Y}$ and $\hatdR_{X/Y}:=\hatdR_{O_X/f^{-1}O_Y}$, both are in $\CAlg(\cD(X,O_Y))$.
		\begin{lm}\label{lm:KatzOdaHodgeCompleted}
			Let $A\to B\to C$ be morphisms of rings with $A\to B$ smooth. \begin{enumerate}
				\item Then there is a natural multiplicative filtration $(F^i)_{i\ge0}$ on $\hatdR_{C/A}$ in $\cD(A)$ with $F^0=\hatdR_{C/A}$. 
				\item For every $i\ge0$, the $i$-th graded piece $\gr_F^i\hatdR_{C/A}$ has a natural lift $\hatdR_{C/B}\otimes_B\Omega_{B/A}^i[-i]$ to $\cD(B)$. 
				\item There is an integer $d\ge0$, with $F^i=0$ for all $i>d$.\end{enumerate}
		\end{lm}\begin{proof}\begin{enumerate}\item
			For every $i\ge0$, let $L^i:=\dR_{C/A}\otimes_{\dR_{B/A}}^L\Fil_H^i\dR_{B/A}\in \DF(A)$ be the $i$-th Katz-Oda filtration on $\dR_{C/A}$ introduced in \cite[Construction 3.12]{guo21period}.  It inherits the Hodge filtration $\Fil_H^{\bullet}$ from that of $\dR_{C/A}$. Thus, $L^{\bullet}\in \CAlg(\Fun(\N^{\op},\DF(A)))$ is a commutative algebra object in $\Fun(\N^{\op},\DF(A))$. 
			Define \[F^i:=\lim_{n\to \infty}\cofib(\Fil_H^nL^i\to L^i)\in \cD(A).\] One has $L^0=\dR_{C/A}$ and $F^0=\hatdR_{C/A}$. The natural morphism $L^{i+1}\to L^i$ induces a morphism $F^{i+1}\to F^i$. Hence, $(F^i)_{i\ge0}$ is an object of $\DF(A)$. 
			
			For every $n>0$, the functor  \[T_n:\Fun(\N^{\op},\DF(A))\to \DF(A), \quad X\mapsto \cofib(X(n)\to X(0))\] is lax symmetric monoidal, so it induces a functor $\CAlg(\Fun(\N^{\op},\DF(A)))\to \CAlg( \DF(A))$. Therefore, $Q_n^{\bullet}:=\cofib(\Fil_H^nL^{\bullet}\to L^{\bullet})$ is naturally an object of $\CAlg( \DF(A))$. Thus, $F^{\bullet}=\lim_nQ_n^{\bullet}$ is naturally an object of $\CAlg( \DF(A))$, hence a multiplicative filtration on $\hatdR_{C/A}$.
			\item By \cite[Lemma 3.13 (1)]{guo21period}, as $A\to B$ is smooth, there is a filtered isomorphism \begin{equation}\label{eq:grKO}\gr_L^i\dR_{C/A}\cong \dR_{C/B}\otimes_B^L \st_i(\Omega_{B/A}^i[-i]),\end{equation} where the right-hand side is equipped with the Day convolution filtration. Therefore, for every $n\ge0$, there is an isomorphism \begin{equation}\label{eq:GuoLi}\gr_L^i(  \frac{\dR_{C/A}}{\Fil_H^n\dR_{C/A}}  )\cong \frac{\dR_{C/B}}{\Fil_H^{n-i}\dR_{C/B}}\otimes_B^L\Omega_{B/A}^i[-i] .\end{equation}
			
			One has \begin{align*}&\gr_F^i\hatdR_{C/A}:=\cofib( F^{i+1}\to F^i ):=\cofib(  \lim_{n\to \infty}L^{i+1}/\Fil_H^nL^{i+1} \to \lim_{n\to \infty}L^i/\Fil_H^nL^i )\\
				\labelrel\cong{CofibLim} &\lim_n\cofib( L^{i+1}/\Fil_H^nL^{i+1} \to L^i/\Fil_H^nL^i )\\
				\cong &\lim_n \gr_L^i(  \frac{\dR_{C/A}}{\Fil_H^n\dR_{C/A}}  )\\
				\labelrel\cong{GuoLi} & \lim_n (\frac{\dR_{C/B}}{\Fil_H^{n-i}\dR_{C/B}}\otimes^L_B\Omega_{B/A}^i[-i])\\
				\labelrel\cong{OmegaDual} &\lim_n (\frac{\dR_{C/B}}{\Fil_H^{n-i}\dR_{C/B}})\otimes_B^L\Omega_{B/A}^i[-i]\\
				\labelrel\cong{OmegaFree}&\hatdR_{C/B}\otimes_B\Omega_{B/A}^i[-i].
			\end{align*}  Because $\cD(A)$ is a stable $\infty$-category (\cite[Proposition 1.3.5.9]{lurie17higher}),  cofiber commutes with limits, which justifies  \eqref{CofibLim}. The isomorphism \eqref{GuoLi} is from \eqref{eq:GuoLi},  \eqref{OmegaDual} uses that $\Omega_{B/A}^i$ is a dualizable object of the symmetric monoidal $\infty$-category $(\cD(B),\otimes^L)$, and \eqref{OmegaFree} uses local freeness of the $B$-module $\Omega_{B/A}^i$.
			
	\item From \cite[Lemma 3.13 (3)]{guo21period}, for every $i\ge n$, $\Fil_H^nL^i\to L^i$ is an equivalence, so $Q_n^i=0$.			There is an integer $d\ge0$ with $\Omega_{B/A}^{d+1}=0$. By \eqref{eq:grKO}, for every $i>d$, one has $\gr_L^i\dR_{C/A}=0$, so $Q_n^{i+1}\to Q_n^i$ is an equivalence. It implies $Q_n^i=0$ and hence $F^i=\lim_nQ_n^i=0$.\qedhere\end{enumerate}
		\end{proof}\begin{cor}\label{cor:KatzOda}
			Let $f:X\to Y$ and $Y\to S$ be  morphisms of finite type of Noetherian schemes over $\Q$, with $Y\to S$ smooth. 
			\begin{enumerate}\item Then there is a natural finite  filtration $(F^i)_{i\ge0}$ on $Ru_{X/S*}O_{X/S}$ in $D(X,O_S)$ with $F^0=Ru_{X/S*}O_{X/S}$. For every $i\ge0$,  $\gr_F^iRu_{X/S*}O_{X/S}$ admits a natural lift $Ru_{X/Y*}O_{X/Y}\otimes_{f^{-1}(O_Y)}f^{-1}\Omega_{Y/S}^i[-i]$ in $D(X,O_Y)$. 
				\item There is a bounded spectral sequence with \[E_1^{p,q}=R^qf_{X/Y*}O_{X/Y}\otimes_{O_Y}\Omega_{Y/S}^p.\] It converges to $R^{\bullet}f_*Ru_{X/S*}O_{X/S}$, and induces a finite filtration on each
				$R^nf_*Ru_{X/S*}O_{X/S}$. 
				\item\label{it:GMcxn} The differential $d_1^{0,q}:R^qf_{X/Y*}O_{X/Y}\to R^qf_{X/Y*}O_{X/Y}\otimes_{O_Y}\Omega_{Y/S}^1$ is an integrable connection relative to $S$.	 \end{enumerate}\end{cor}
		\begin{proof}\begin{enumerate}\item By \cite[\href{https://stacks.math.columbia.edu/tag/0A3V}{Tag 0A3V}]{stacks-project}, the dimension of the fibers of $Y\to S$ is bounded. Then by \cite[\href{https://stacks.math.columbia.edu/tag/02G1}{Tag 02G1}]{stacks-project}, there is an integer $d\ge0$ with $\Omega_{Y/S}^i=0$ for all $i>d$.
				By Lemma \ref{lm:KatzOdaHodgeCompleted}, one can prove that there is a natural multiplicative filtration $(F^i)_{i\ge0}$ on $\hatdR_{X/S}$ in $\cD(X,O_S)$ with $F^0=\hatdR_{X/S}$, $F^j=0$ for all $j>d$, and a natural equivalence \[\gr_F^i\hatdR_{X/S}\cong \hatdR_{X/Y}\otimes_{f^{-1}O_Y}f^{-1}\Omega_{Y/S}^i[-i]\] for every integer $i$. 
				By \cite[Remark 4.28]{bhatt12completions}, there exist natural equivalences $Ru_{X/S*}O_{X/S}\cong \hatdR_{X/S}$ and $\quad Ru_{X/Y*}O_{X/Y}\cong \hatdR_{X/Y}$, so the filtration on $\hatdR_{X/S}$ is transported to a filtration on $Ru_{X/S*}O_{X/S}$. 
				
				\item For integers $p,q$, set \[D_1^{p,q}:=R^{p+q}f_*F^p, \quad E_1^{p,q}:=R^qf_*(Ru_{X/Y*}O_{X/Y}\otimes_{f^{-1}(O_Y)}f^{-1}\Omega_{Y/S}^p).\] By the projection formula \cite[III, Exercise 8.3]{hartshorne2013algebraic}, as $f^{-1}\Omega_{Y/S}^p$ is finite locally free over $f^{-1}(O_Y)$, there is a canonical isomorphism $R^qf_{X/Y*}O_{X/Y}\otimes_{O_Y}\Omega_{Y/S}^p\iso E_1^{p,q}$.
				Let \[i:D_1^{p+1,q-1}\to D_1^{p,q},\quad j:D_1^{p,q}\to E_1^{p,q}\] be the morphisms induced by \[F^{p+1}\to F^p,\quad F^p\to \gr_F^pRu_{X/S*}O_{X/S},\]respectively. Let $k:E_1^{p,q}\to D_1^{p+1,q}$ be the connection morphism in the long exact sequence induced by the exact triangle $F^{p+1}\to F^p\to \gr_F^pRu_{X/S*}O_{X/S}\overset{+1}{\to}$ in $D(X,O_S)$.
				
				Let $D_1:=\oplus_{p,q\in\Z}D_1^{p,q}$ and $E_1:=\oplus_{p,q\in\Z}E_1^{p,q}$. Then \[\begin{tikzcd}
					D_1 \arrow[rr, "i"] &                     & D_1 \arrow[ld, "j"] \\
					& E_1 \arrow[lu, "k"] &                    
				\end{tikzcd}\] is an exact couple. As there are only finitely many integers $p$ with $\Omega_{Y/S}^p\neq0$, the spectral sequence associated with the exact couple is bounded. By the classical convergence theorem \cite[Theorem 5.9.7]{weibel1995introduction}, the spectral sequence converges to $R^{\bullet}f_*Ru_{X/S*}O_{X/S}$.
				\item As the filtration $(F^i)_{i\ge0}$ on $\hatdR_{X/S}$ is multiplicative, one can prove the result similarly to \cite[Theorem 1]{katz1968differentiation}.\qedhere
			\end{enumerate}
		\end{proof}

	\section{Algebraic infinitesimal topos}
Let $X$ be a scheme locally of finite type over a field $k$. The infinitesimal site $\Inf(X/k)$ contains objects $(U,T)$ with $T$ non-Noetherian. We introduce a subsite of $\Inf(X/k)$, which consists of objects with finiteness condition.

Let $\Inf(X/k)^{\alg}$ be the full subcategory of $\Inf(X/k)$ of objects $(U,T)$ with $T$ separated of finite type over $k$. Let $\Inf(X/k)^{\eft}$ be the full subcategory of $\Inf(X/k)$ of objects $(U,T)$ admitting a morphism \[(U,T)\to (V,Z)\] in $\Inf(X/k)$ with $(V,Z)\in \Inf(X/k)^{\alg}$. Endow $\Inf(X/k)^{\alg}$ and $\Inf(X/k)^{\eft}$ with the topology induced by $\Inf(X/k)$ in the sense of \cite[III, 3.1]{SGA4-1}, so that both are sites. Let $(X/k)_{\inf}^{\alg}$ be the topos associated with the site $\Inf(X/k)^{\alg}$.%
\begin{lm}\label{lm-eft}
	The restriction functor $\Sh(\Inf(X/k))\to \Sh(\Inf(X/k)^{\eft})$ is an equivalence of categories. 
\end{lm}\begin{proof}By \cite[III, Théorème 4.1]{SGA4-1}, it remains to prove that 
	every $(U,T)\in \Inf(X/k)$ can be covered by objects in $\Inf(X/k)^{\eft}$. Thus, one may assume that $T$ is affine.
	As $X$ is locally of finite type over $k$, one may choose a closed immersion $U\to \bA_k^n$ over $k$ for some integer $n>0$. Since $\bA_k^n$ is formally smooth over $k$ and $U\to T$ is a nilpotent thickening of affine schemes, there is a morphism $T\to \bA_k^n$ fitting into a commutative diagram \begin{center}
		\begin{tikzcd}
			U \arrow[r, hook] \arrow[d, equal] & T \arrow[d, dashed] \arrow[rd] &         \\
			U \arrow[r, hook]           & \bA_k^n \arrow[r]              & \Spec k.
		\end{tikzcd}
	\end{center} Then there is an integer $m$ with $T\to \bA_k^n$ factoring through the affine variety $\Delta_U^m(\bA_k^n)$. Then $(U,\Delta_U^m(\bA_k^n))\in\Inf(X/k)^{\alg}$, and $(U,T)\to (U,\Delta_U^m(\bA_k^n))$ is a morphism in $\Inf(X/k)$. Hence $(U,T)$ is in $\Inf(X/k)^{\eft}$.
\end{proof}
The inclusion functor $u:\Inf(X/k)^{\alg}\to \Inf(X/k)$ is continuous and cocontinuous. By \cite[\href{https://stacks.math.columbia.edu/tag/00XO}{Tag 00XO}]{stacks-project}, it defines a morphism of topoi \[\iota_{X/k}:(X/k)_{\inf}^{\alg}\to (X/k)_{\inf}\] with $\iota_{X/k}^{-1}=u^s$ as functors $\Sh(\Inf(X/k))\to \Sh(\Inf(X/k)^{\alg})$. Let $O_{X/k}^{\alg}:=\iota_{X/k}^{-1}O_{X/k}$. Then for every $(U,T)\in \Inf(X/k)^{\alg}$, $(O_{X/k}^{\alg})_T=O_T$. Moreover, $((X/k)_{\inf}^{\alg},O_{X/k}^{\alg})$ is a ringed topos, and $\iota_{X/k}$ is a morphism of ringed topoi.
\begin{lm}\label{lm-projtolft}
	The inclusion  $u:\Inf(X/k)^{\alg}\to \Inf(X/k)$ defines a morphism of ringed topoi $p_{X/k}:(X/k)_{\inf}\to (X/k)_{\inf}^{\alg}$. Furthermore, \[p_{X/k*}=u^s=\iota_{X/k}^{-1}:\Sh(\Inf(X/k))\to \Sh(\Inf(X/k)^{\alg})\] is an exact functor, and $p_{X/k}\circ \iota_{X/k}=\id_{(X/k)_{\inf}^{\alg}}$ up to a canonical isomorphism. 
\end{lm}\begin{proof}The functor $u:\Inf(X/k)^{\alg}\to \Inf(X/k)$ factors through a continuous functor $u:\Inf(X/k)^{\alg}\to \Inf(X/k)^{\eft}$.
	We prove that it induces a morphism of sites $ \Inf(X/k)^{\eft}\to \Inf(X/k)^{\alg}$. For every object $(U,T)\in  \Inf(X/k)^{\eft}$, let $I_T$ be the category of morphisms $h:(U,T)\to (V,Z)$ in $\Inf(X/k)$ with $(V,Z)\in \Inf(X/k)^{\alg}$.
	By \cite[\href{https://stacks.math.columbia.edu/tag/00X5}{Tag 00X5}]{stacks-project}, it remains to prove that  $I_T^{\op}$ is a filtered category. By definition of $ \Inf(X/k)^{\eft}$, $I_T$ is nonempty. By Lemma \ref{lm-pdprorep}, it is connected. Then from Lemma \ref{lm:g-equalizer}, $I_T^{\op}$ is filtered.
	
	The constructed morphism of sites $ \Inf(X/k)^{\eft}\to \Inf(X/k)^{\alg}$ induces a morphism of topoi \[\Sh(\Inf(X/k)^{\eft})\to (X/k)_{\inf}^{\alg}.\] Combined with Lemma \ref{lm-eft}, it defines a morphism of topoi $p_{X/k}:(X/k)_{\inf}\to (X/k)_{\inf}^{\alg}$. 
	
	Fix a sheaf $F\in \Sh(\Inf(X/k)^{\alg})$. Define a functor \[F_T:I_T^{\op}\to\Set, \quad \left(h:(U,T)\to (V,Z)\right)\mapsto F(V,Z).\] Then by construction, $p_{X/k}^{-1}F$ is the sheafification of the presheaf \[\Inf(X/k)^{\op}\to\Set,\quad (U,T)\mapsto \colim_{I_T^{\op}}F_T.\]As every object $\phi:(U,T)\to (W,S)$ of $I_T$ induces a ring map $O_S(S)\to O_T(T)$, there is a natural morphism $p_{X/k}^{-1}O_{X/k}^{\alg}\to O_{X/k}$. Thus, $p_{X/k}:(X/k)_{\inf}\to (X/k)_{\inf}^{\alg}$ is a morphism of ringed topoi.
	
	Let ${}_TI$ be the category of morphisms $\psi:(V,Z)\to (U,T)$ in $\Inf(X/k)$ with $(V,Z)\in \Inf(X/k)^{\alg}$.
	Consider the functor \[{}_TF:{}_TI^{\op}\to \Set, \quad\left( \psi:(V,Z)\to (U,T)\right)\mapsto F(V,Z).\] 
	By construction,   one has $(\iota_{X/k*}F)(U,T)=\lim_{{}_TI^{\op}}{}_TF$. When $(U,T)\in \Inf(X/k)^{\alg}$, $\Id_{(U,T)}$ is a final object of ${}_TI$, so $(\iota_{X/k*}F)(U,T)=F(U,T)$. This shows $p_{X/k*}\iota_{X/k*}=\iota_{X/k}^{-1}\iota_{X/k*}=\Id_{\Sh(\Inf(X/k)^{\alg})}$.
\end{proof}The formation of  infinitesimal topos is functorial, in the sense that for every commutative square \begin{equation}\label{eq:changeXS}
\begin{tikzcd}
	X' \arrow[r, "g"] \arrow[d, "f'"] & X \arrow[d, "f"] \\
	S' \arrow[r, "u"]                 & S               
\end{tikzcd}
\end{equation}of schemes, there is a canonical morphism of ringed topoi $g_{\inf}:(X'/S')_{\inf}\to (X/S)_{\inf}$. One can prove this functoriality with Lemmas \ref{lm-pdprorep} and \ref{lm:g-equalizer}, whose proofs are omitted.
The product of two objects in $\Inf(X/S)$ may not be representable. Lemma \ref{lm-pdprorep} shows that it is still ind-representable. \begin{lm}\label{lm-pdprorep}
	Let $S$ be a scheme, $X,Y$ be schemes over $S$. For $i=1,2$, let $(U_i,T_i)$ be an  object of $\Inf(X/S)$. Let $U=U_1\cap U_2$. Let $q_i:T_i\to Y$ be a morphism over $S$ with $q_1|_U=q_2|_U$ as morphism $U\to Y$. Then there is a direct system of objects $(U,T^m)_{m\ge0}$ in $\Inf(X/S)$, each of which is equipped with two morphisms $p_i^m:(U,T^m)\to (U_i,T_i)$ in $\Inf(X/S)$, with the following universal property. Given a commutative square \eqref{eq:changeXS}, let $(U',T')\in \Inf(X'/S')$. Consider a solid commutative diagram \begin{center}
		\begin{tikzcd}
			T' \arrow[dd] \arrow[r, "h^m"', dashed] \arrow[rr, "h_1", bend left] \arrow[rd, "h_2"'] & T^m \arrow[d, "p_2^m"] \arrow[r, "p_1^m" description] & T_1 \arrow[d, "q_1"] \\
			& T_2 \arrow[r, "q_2"] \arrow[rd]                       & Y \arrow[d]          \\
			S' \arrow[rr,"u"]                                                                           &                                                       & {S,}                
		\end{tikzcd}
	\end{center}where $h_i:T'\to T_i$ ($i=1,2$) are $g$-morphisms. Then there is an integer $m\ge0$, and a $g$-morphism $h^m:T'\to T^m$ keeping the diagram commutative. Moreover, such a $h^m:T'\to T^m$ is unique once $m$ is determined.
\end{lm}
\begin{lm}\label{lm:g-equalizer}
	Let $X$, $Y$ be schemes over $S$. Let $(U,T)\in\Inf(X/S)$. Let $q_1,q_2:T\to Y$ be two morphisms over $S$ with $q_1|_U=q_2|_U$. Then there is an object $(U,T_0)$ and a morphism $p:(U,T_0)\to (U,T)$  in $\Inf(X/S)$ with $q_1\circ p=q_2\circ p$ as morphism $T_0\to Y$, such that the following universal property holds. For every commutative square \eqref{eq:changeXS}, every object $(U',T')\in\Inf(X'/S')$ and every $g$-morphism $h:T'\to T$ with $q_1\circ h=q_2\circ h$, i.e., making the diagram \begin{center}
		\begin{tikzcd}
			T' \arrow[rr, "h", bend left] \arrow[r, "h_0"', dashed] & T_0 \arrow[r, "p"'] & T \arrow[r, "q_1", shift left] \arrow[r, "q_2"', shift right] & Y
		\end{tikzcd}
	\end{center}commutative, 
	there is a unique $g$-morphism $h_0:T'\to T_0$ with $p\circ h_0=h$ as morphism $T'\to T$.   
\end{lm}

Restricting from the small infinitesimal topos to the algebraic infinitesimal topos preserves the cohomology.
\begin{cor}
	Let $A$ be a sheaf of rings on $\Inf(X/k)$. Let $F$ be a bounded below complex of $A$-modules on $\Inf(X/k)$. Then there is a canonical isomorphism \[R\Gamma((X/k)_{\inf},F)\iso R\Gamma((X/k)_{\inf}^{\alg},\iota_{X/k}^{-1}F)\] in $D^+(\Gamma((X/k)_{\inf},A))$.
\end{cor}\begin{proof}
	It follows from Lemma \ref{lm-projtolft} and the canonical isomorphism of functors \[R\Gamma((X/k)_{\inf},\cdot)\iso R\Gamma((X/k)_{\inf}^{\alg},\cdot)\circ Rp_{X/k*}:\quad D^+(A)\to D^+(\Gamma((X/k)_{\inf},A)) .\]
\end{proof}
\section{Analytic infinitesimal topos} Given a complex algebraic variety $X$, we do not know how to construct a comparison morphism between the infinitesimal cohomology $H^*_{\inf}(X/\C)$ and the Betti cohomology $H^*(X^{\an},\C)$ directly. Instead, we introduce an auxiliary site $\Inf(X^{\an})$, which is a complex analytic analog of the infinitesimal site. Then we compare both cohomology groups with the cohomology group $H^*_{\inf}(X^{\an})$ defined by the site $\Inf(X^{\an})$.

Let $M$ be a complex analytic space in the sense of \cite[Définition 2.1]{SHC_1960-1961__13_1_A5_0}. Let $M_{\cl}$ be the topos associated with the topological space underlying $M$. Let $\Inf(M)$ be the category of pairs $(U,T)$, where $U$ is an open subset of $M$, and $U\hookrightarrow T$ is a nilpotent thickening of complex analytic spaces. Morphisms and covering families are defined similar to the infinitesimal topos $\Inf(X/S)$ for schemes. Similar to $O_{X/S}$, there is a structure sheaf $O_{M,\inf}$ on $\Inf(M)$. Let $M_{\inf}$ be the  topos corresponding to $\Inf(M)$.
Parallel to Remark \ref{rk:enoughpoint},  every $(U,T)\in \Inf(M)$ and every $t\in T$ define a point of topos $\xi_{T,t}:P\to M_{\inf}$, and the family of points $\{\xi_{T,t}\}_{(U,T)\in\Inf(M),\,t\in T}$ is conservative.
Similar to the construction of $u_{X/S}:(X/S)_{\inf}\to X_{\Zar}$, there is a canonical morphism of topoi $u_M:M_{\inf}\to M_{\cl}$.

Let $X$ be a scheme locally of finite type over $\C$. Let $\phi_X:X^{\an}_{\cl}\to X_{\Zar}$ be the morphism of topoi induced  by the continuous map $X^{\an}\to X$. 
Let $\Inf(X^{\an})^{\eft}$ be the full subcategory of $\Inf(X^{\an})$ of objects $(U,T)$ admitting a morphism $(U,T)\to (V^{\an},Z^{\an})$ for certain $(V,Z)\in\Inf(X/\C)^{\alg}$. Endow it with the topology induced by $\Inf(X^{\an})$.\begin{lm}\label{lm:eft ana}
	The restriction functor $\Sh(\Inf(X^{\an}))\to \Sh(\Inf(X^{\an})^{\eft})$ is an equivalence of categories.
\end{lm}
\begin{proof}
	The proof is similar to that of Lemma \ref{lm-eft}. We prove that every $(U,T)\in \Inf(X^{\an})$ can be covered by objects in $\Inf(X^{\an})^{\eft}$. Shrinking $X$, one may assume that $X$ is affine. Since $X$ is of finite type over $\C$, one can choose  a closed immersion $X\to \bA_{\C}^n$ for some integer $n>0$. As $U\to T$ is a nilpotent thickening, locally on $T$, there is a morphism $h:T\to \C^n$ fitting into a commutative diagram \begin{center}
		\begin{tikzcd}
			U \arrow[r, hook] \arrow[d, hook] & T \arrow[d, "h", dashed] \\
			X^{\an} \arrow[r, hook]           & \C^n.                    
		\end{tikzcd}
	\end{center}There is an integer $m>0$ such that $h:T\to \C^n$ factors through $\Delta_{X^{\an}}^m(\C^n)$, which is the analytification of $\Delta_X^m(\bA^n)$. Then $(X,\Delta_X^m(\bA^n))\in \Inf(X/\C)^{\alg}$, and there is a morphism $(U,T)\to (X^{\an},(\Delta_X^m(\bA^n))^{\an})$ in $\Inf(X^{\an})$.
\end{proof}\begin{lm}\label{lm:analytification of inf topos}
	The analytification functor \[u: \Inf(X/\C)^{\alg}\to \Inf(X^{\an}),\quad (U,T)\mapsto (U^{\an},T^{\an}) \]induces a morphism of ringed topoi $\epsilon_X:X^{\an}_{\inf}\to (X/\C)_{\inf}^{\alg}$. 
\end{lm}\begin{proof}
	By \cite[XII, 1.2]{SGA1}, the analytification functor $\Phi$ from the category of schemes locally of finite type over $\C$ to the category of complex analytic spaces commutes with finite projective limits. So
	$u: \Inf(X/\C)^{\alg}\to \Inf(X^{\an})^{\eft} $ is a continuous functor. 
	For every $(U,T)\in\Inf(X^{\an}) $, let $I_T$ be the category of morphisms $\phi:(U,T)\to (V^{\an},Z^{\an})$ in $\Inf(X^{\an})$ with $(V,Z)\in \Inf(X/\C)^{\alg}$. 
	Assume $(U,T)\in\Inf(X^{\an})^{\eft}$, so that $I_T$ is nonempty. By Lemma \ref{lm-pdprorep}, as $\Phi$ preserves finite products, $I_T$ is connected. From Lemma \ref{lm:g-equalizer}, as $\Phi$ preserves 
	equalizers, $I_T^{\op}$ is a filtered category. Then by  \cite[\href{https://stacks.math.columbia.edu/tag/00X5}{Tag 00X5}]{stacks-project}, the continuous functor $u: \Inf(X/\C)^{\alg}\to \Inf(X^{\an})^{\eft}$ defines a morphism of sites \[\Inf(X^{\an})^{\eft} \to  \Inf(X/\C)^{\alg}.\] Together with  Lemma \ref{lm:eft ana}, it induces a morphism of  topoi $\epsilon_X:X^{\an}_{\inf}\to (X/\C)_{\inf}^{\alg}$, such that for every sheaf $G\in\Sh(  \Inf(X^{\an} ) )$, $\epsilon_{X*}G$ is the sheaf \[\Inf(X/\C)^{\alg,\op}\to\Set,\quad (V,Z)\mapsto G(V^{\an},Z^{\an}).\] 
	
	For every $(U,T)\in\Inf(X^{\an})$ and every $F\in \Sh(\Inf(X/\C)^{\alg})$, define a functor \[F_T:I_T^{\op}\to \Set,\quad \left(\phi:(U,T)\to (V^{\an},Z^{\an})\right)\mapsto F(V,Z).\] Then $\epsilon_X^{-1}F$ is the sheafification of the presheaf \begin{equation}\label{epsilon pullback}
		\Inf(X^{\an})^{\op}\to\Set,\quad (U,T)\mapsto \colim_{I_T^{\op}}F_T.
	\end{equation} For every object $\phi:(U,T)\to (V^{\an},Z^{\an})$ of $I_T$, there is a canonical ring map $O_Z(Z)\to O_T(T)$. Thus, for $F=O_{X/\C}$ one gets  a ring map \[\colim_{I_T^{\op}}F_T\to O_T(T).\]  Whence, there is a canonical morphism $\epsilon_X^{-1}O_{X/\C}^{\alg}\to O_{X^{\an},\inf}$ of sheaves of rings on $\Inf(X)^{\an}$. Thus, $\epsilon_X$ is a morphism  of ringed topoi. \end{proof}
\begin{lm}\label{lm:anainftopos}
	The diagram \begin{equation}\label{dig ana inf alg inf}
		\begin{tikzcd}
			X^{\an}_{\inf} \arrow[r, "\epsilon_X"] \arrow[d, "u_{X^{\an}}"] & (X/\C)^{\alg}_{\inf} \arrow[r, "\iota_{X/\C}"] & (X/\C)_{\inf} \arrow[d, "u_{X/\C}"] \\
			X_{\cl}^{\an} \arrow[rr, "\phi_X"]                              &                                           & X_{\Zar}                           
		\end{tikzcd}
	\end{equation} of topoi is commutative. 
\end{lm}\begin{proof}
	We construct a canonical morphism of functors \begin{equation}\label{anainf-alginf}\epsilon_X^{-1}\iota_{X/\C}^{-1}u_{X/\C}^{-1}\to u_{X^{\an}}^{-1}\phi_X^{-1}:\quad \Sh(X)\to \Sh(\Inf(X^{\an})) \end{equation}as follows. For every $F\in \Sh(X)$ and every $(V,Z)\in\Inf(X/\C)^{\alg}$, one has \begin{gather*}
		(\iota_{X/\C}^{-1}u_{X/\C}^{-1}F)(V,Z)=(u_{X/\C}^{-1}F)(V,Z)=F(V),\\
		(\epsilon_{X*}u_{X^{\an}}^{-1}\phi_X^{-1}F)(V,Z)=(u_{X^{\an}}^{-1}\phi_X^{-1}F)(V^{\an},Z^{\an})=(\phi_X^{-1}F)(V^{\an}).
	\end{gather*}  The natural maps $F(V)\to (\phi_X^{-1}F)(V^{\an})$ induce a morphism in $\Sh(\Inf(X/\C)^{\alg})$\[\iota_{X/\C}^{-1}u_{X/\C}^{-1}F\to \epsilon_{X*}u_{X^{\an}}^{-1}\phi_X^{-1}F.\]  By adjunction, it induces a morphism \[\epsilon_X^{-1}\iota_{X/\C}^{-1}u_{X/\C}^{-1}F\to u_{X^{\an}}^{-1}\phi_X^{-1}F\] in $\Sh(\Inf(X^{\an}))$ which is functorial in $F$. 
	
	We prove that \eqref{anainf-alginf} is an isomorphism. As the family of points $\{\xi_{T,t}\}$ is conservative, it suffices to prove that   for every $(U,T)\in \Inf(X^{\an})$ and every $t\in T$, the induced morphism \[\xi_{T,t}^{-1}\epsilon_X^{-1}\iota_{X/\C}^{-1}u_{X/\C}^{-1}F\to \xi_{T,t}^{-1}u_{X^{\an}}^{-1}\phi_X^{-1}F\] is an isomorphism.   Let $x\in U\subset X^{\an}$ be the preimage of $t$. Define a category $I_t$, whose objects are \emph{Zariski} open neighborhoods of $x$ in $X$, and whose morphisms are inclusions. Define a functor \[F_t:I_t^{\op}\to \Set, \quad V\mapsto F(V).\] Then  \begin{equation}\label{anainf}\xi_{T,t}^{-1}u_{X^{\an}}^{-1}\phi_X^{-1}F=\left((u_{X^{\an}}^{-1}\phi_X^{-1}F)_T\right)_t=(\phi_X^{-1}F)_x=F_x=\colim_{I_t^{\op}}F_t.\end{equation}

	Similarly, let $I_T$ be the category of morphisms $(U,T)\to (V^{\an},Z^{\an})$ in $\Inf(X^{\an})$ with $(V,Z)\in \Inf(X/\C)^{\alg}$. 
	Define a functor \[F_T:I_T^{\op}\to \Set, \quad \left((U,T)\to (V^{\an},Z^{\an})\right)\mapsto F(V).\] From \eqref{epsilon pullback}, $\epsilon_X^{-1}\iota_{X/\C}^{-1}u_{X/\C}^{-1}F$ is the sheafification of the presheaf \[\Inf(X^{\an})^{\eft,\op}\to \Set, \quad (U,T)\mapsto\colim_{I_T^{\op}}F_T.\]
	Define a category $I_{T,t}$ as follows. An object of it is a morphism $(U_0,T_0)\to (V^{\an},Z^{\an})$ in $\Inf(X^{\an})$, where $T_0$ is an open neighborhood  of $t$ in $T$, $U_0:=U\times_TT_0$ and $(V,Z)\in \Inf(X/\C)^{\alg}$. There is a forgetful functor \[I_{T,t}\to I_t,\quad \left((U_0,T_0)\to (V^{\an},Z^{\an})\right)\mapsto V.\]
	Define a functor \[F_{T,t}:I_{T,t}^{\op}\to \Set, \quad \left((U_0,T_0)\to (V^{\an},Z^{\an})\right)\mapsto F(V),\] which is the composition $I_{T,t}^{\op}\to I_t^{\op}\overset{F_t}{\to}\Set$.
	Then \begin{equation}\label{infana}\xi_{T,t}^{-1}\epsilon_X^{-1}\iota_{X/\C}^{-1}u_{X/\C}^{-1}F=\colim_{T_0}\colim_{I_{T_0}^{\op}}F_{T_0}=\colim_{I_{T,t}^{\op}}F_{T,t},\end{equation}where $T_0$ runs through the open neighborhoods of $t$ in $T$.

	By \cite[\href{https://stacks.math.columbia.edu/tag/04E7}{Tag 04E7}]{stacks-project}, to show that the right hand sides of \eqref{anainf} and \eqref{infana} coincide, it suffices to prove that for every $(U,T)\in \Inf(X^{\an})$ and every $t\in T$, the forgetful functor $I_{T,t}\to I_t$ is initial. 
	\begin{enumerate}
		\item For every $V\in I_t$, we need to find an object $(U_0,T_0)\to (W^{\an},S^{\an})$ of $I_{T,t}$ with $W\subset V$. Shrinking $V$ to an affine neighborhood of $x$ in $X$, one may assume that $V$ is affine. The remaining proof is similar to that of Lemma \ref{lm:eft ana}. Choose a closed immersion $V\to \bA^n_{\C}$ over $\C$. Take an open neighborhood $U_0$ of $x$ in $V^{\an}\cap U$. Let $T_0$ be the image of $U_0\hookrightarrow U\hookrightarrow T$, which is an open subset of $T$. Then $U_0\to T_0$ is a nilpotent thickening of complex analytic spaces. As $\C^n$ is a complex manifold, shrinking $U_0$ and $T_0$ one may assume that there is a morphism $h:T_0\to \C^n$ extending $U_0\hookrightarrow V^{\an}\hookrightarrow \C^n$. Then $h:T_0\to \C^n$ factors through  $\Delta^m_V(\bA^n)^{\an}$ for some $m\ge0$, and $(U_0,T_0)\to (V^{\an},\Delta^m_V(\bA^n)^{\an})$ is an object of $I_{T,t}$.
		\item For every $W\in I_t$ and any two objects $\psi:(U_0,T_0)\to (V,Z)^{\an}$ and $\psi':(U'_0,T'_0)\to (V',Z')^{\an}$ of $I_{T,t}$ with $V\subset W$ and $V'\subset W$, we shall find an object $\psi'':(U''_0,T''_0)\to (V'',Z'')^{\an}$ of $I_{T,t}$ and two morphisms $\psi''\to \psi$ and $\psi''\to \psi'$. This follows from Lemma \ref{lm-pdprorep}. \qedhere
	\end{enumerate}
\end{proof}The proof of Theorem \ref{thm:analytic V 2.3.2} is similar to that of Theorem \ref{thm:V232}, for whose proof we use Cartan's Theorem B instead of Serre's vanishing theorem.
\begin{thm}\label{thm:analytic V 2.3.2}Let $X\to Y$ be a closed immersion of complex analytic spaces, with $Y$ a complex manifold.
	Let $E$ be a finite locally free $O_Y$-module with an integrable connection. Let $\cE$ be the crystal in $O_{X,\inf}$-modules on $\Inf(X)$ defined by $E$. Let $\Omega_Y^{\bullet}$ be the complex of sheaves of holomorphic differential forms on $Y$. Let $\hat{\Omega}_Y^{\bullet}$ be its formal completion along $X$. Then there is a canonical isomorphism $Ru_{X*}\cE\to E\otimes_{O_Y}\hat{\Omega}_Y^{\bullet}$ in $D^+(X,\C)$.
\end{thm}
\section{Comparison of infinitesimal cohomology and singular cohomology}
We finish the proof of \cite[Conjecture 4.2]{grothendieck68crystals}. 
\begin{thm}\label{thm:Gro conj}
	Let $X$ be a scheme locally of finite type over $\C$. Then the canonical morphisms in $D^+(\C)$
	\begin{equation}\label{inf vs Betti}
		R\Gamma_{\inf}(X/\C)\to R\Gamma_{\inf}(X^{\an})\leftarrow R\Gamma(X^{\an},\C)\end{equation} are isomorphisms. In particular, for every $i\ge0$, there exists a canonical commutative diagram \begin{equation*}
\begin{tikzcd}
	{H^i(X^{\an},\C)}\arrow[r, equal]  \arrow[d] & H^i_{\inf}(X/\C) \arrow[d]          &              \\
	H^i_{\dR}(X^{\an})                    & H^i_{\dR}(X/\C) \arrow[r] \arrow[l] & {H^i(X,O_X).}
\end{tikzcd}
	\end{equation*}
\end{thm}\begin{proof}We use the notation in Diagram \eqref{dig ana inf alg inf}. From Lemma \ref{lm:analytification of inf topos}, there is a natural morphism in $D^+(\Inf(X/\C),O_{X/\C})$ \[O_{X/\C}\to R(\iota_{X/\C}\epsilon_X)_*O_{X^{\an},\inf}.\]  By  Lemma \ref{lm:anainftopos}, it induces a morphism \[\alpha:Ru_{X/\C*}O_{X/\C}\to R\phi_{X*}Ru_{X^{\an}*}O_{X^{\an},\inf}\] in $D^+(X,\C)$.
	By adjunction, the morphism $u_{X^{\an}}^{-1}\C\to O_{X^{\an},\inf}$ in $\Sh(\Inf(X^{\an}))$ induces a morphism $\C\to Ru_{X^{\an}*}O_{X^{\an},\inf}$ in $D^+(X^{\an},\C)$, and hence a morphism \[\beta:R\phi_{X*}\C\to R\phi_{X*}Ru_{X^{\an}*}O_{X^{\an},\inf}\] in $D^+(X,\C)$.
	
	We prove that $\alpha$ and $\beta$ are isomorphisms. It remains to prove that for every integer $q$, both morphisms of sheaves on $X$ \[ \cH^qRu_{X/\C*}O_{X/\C}\overset{\cH^q(\alpha)}{\to} \cH^qR\phi_{X*}Ru_{X^{\an}*}O_{X^{\an},\inf}\overset{	\cH^q(\beta)}{\leftarrow} \cH^qR\phi_{X*}\C \]
are isomorphisms. By \cite[\href{https://stacks.math.columbia.edu/tag/0BKJ}{Tag 0BKJ}]{stacks-project}, it suffices to prove that for every affine open subset $U$ of $X$, the maps \[H^q(U,Ru_{X/\C*}O_{X/\C})\overset{ \alpha^q}{\to} H^q(U,R\phi_{X*}Ru_{X^{\an}*}O_{X^{\an},\inf})\overset{\beta^q}{\leftarrow} 	H^q(U,R\phi_{X*}\C)\] are isomorphisms.
	
	The formation of $u_{X/\C}:(X/\C)_{\inf}\to X_{\Zar}$ and $\phi_X:X_{\cl}\to X_{\Zar}$ commutes with restriction  to open subsets of $X$, so we may assume that $X=U$ is \emph{affine}, and we need to prove that the maps \begin{equation}\label{inf-inf-Betti}H^q_{\inf}(X/\C)\overset{\alpha^q}{\to} R^q\Gamma(X^{\an}_{\inf},O_{X^{\an},\inf})\overset{\beta^q}{\leftarrow} H^q(X^{\an},\C)\end{equation} are isomorphisms.
	
As $X$ is affine, one may	choose a smooth algebraic variety $Y$ and a closed immersion $X\to Y$ over $\C$. By Theorems \ref{thm:V232} \ref{inf=dR} and \ref{thm:analytic V 2.3.2}, the maps in \eqref{inf-inf-Betti} are identified with the functorial maps \[H^q(X,\hat{\Omega}_{Y/\C}^{\bullet})\overset{\alpha^q}{\to}H^q(X^{\an},\hat{\Omega}_{Y^{\an}})\overset{\beta^q}{\leftarrow}H^q(X^{\an},\C).\]  By \cite[IV, Theorem 1.1]{hartshorne75rham}, both are isomorphisms.
	
	For a general $X$, applying $R\Gamma(X,\cdot):D^+(X,\C)\to D^+(\C)$ to the  isomorphisms $\alpha$ and $\beta$, one gets the isomorphisms in \eqref{inf vs Betti}.  The second statement follows from \eqref{eq-V2.3.16}.
\end{proof}\begin{rk}\label{inf fil vs Hdg fil}
	Let $X$ be a scheme separate of finite type over $\C$. Deligne \cite[Proposition 8.2.2]{deligne1974theorie} shows that the singular cohomology $H^*(X^{\an},\Z)$ carries a natural  mixed Hodge structure. Using the isomorphism $H^*(X^{\an},\C)\cong H^*_{\inf}(X/\C)$ from Theorem \ref{thm:Gro conj},
	we compare  the Hodge filtration on $H^*(X^{\an},\C)$ and the infinitesimal filtration on $H^*_{\inf}(X/\C)$.
	\begin{enumerate}
		\item\label{smooth inf Hdg} Assume that $X$ is smooth over $\C$. We show that the infinitesimal filtration is coarser than the Hodge filtration, i.e., $F^qH^i(X^{\an},\C)\subset F^qH^i_{\inf}(X/\C)$ for all $q,i\ge0$. From Corollary \ref{cor:inf fil Hodge fil}, the isomorphism $H^i_{\inf}(X/\C)\iso H^i_{\dR}(X/\C)$ identifies the infinitesimal filtration with the naive Hodge filtration, i.e., $F^qH^i_{\inf}(X/\C)\iso F^qH^i_{\dR}(X/\C)$. 	By \cite[Thm.~1']{grothendieck1966rham}, as $X$ is smooth over $\C$, there is a natural isomorphism \begin{equation}\label{Gro sing=dR}H^i(X^{\an},\C)\cong H^i_{\dR}(X/\C).\end{equation} 
		By Hironaka's resolution of singularities, there is a smooth compactification $j:X\hookrightarrow \bar{X}$ over $\C$ with $D:=\bar{X}\setminus X$ a normal crossing divisor.
		 The algebraic logarithmic de Rham complex $\Omega_{\bar X/\C}^{\bullet}\<D\>$ is a $\C$-linear complex of \emph{algebraic} coherent sheaves on $\bar X$,
		 which is a subcomplex of $j_*\Omega_{X/\C}^{\bullet}$.
		By \cite[Théorème 3.2.5 (i)]{deligne1971theorie}, it defines the Hodge filtration on $H^*(X^{\an},\C)\cong H^*(\bar{X},\Omega_{\bar X/\C}^{\bullet}\<D\>)$. The  isomorphism $j^*\Omega_{\bar X}^{\bullet}\<D\>\iso \Omega_{X/\C}^{\bullet}$ shows that \eqref{Gro sing=dR} restricts to an injection \begin{align*}F^qH^i(X^{\an},\C)=&\im(H^i(\bar{X},\Omega_{\bar X/\C}^{\ge q}\<D\>)\to H^i(\bar{X},\Omega_{\bar X/\C}^{\bullet}\<D\>) )\\
		\subset &\im(H^i(X,\Omega_{X/\C}^{\ge q})\to H^i(X,\Omega_{X/\C}^{\bullet}) )=F^qH^i_{\dR}(X/\C).\end{align*} As \cite[Example 3.4.9]{zein14mixed} shows, there is a smooth affine curve $X$ such that the inclusion is strict.

		\item\label{singular inf Hdg} Assume that $X$ is proper over $\C$. We recall why the infinitesimal filtration is finer than the Hodge filtration, i.e.,   \begin{equation}\label{inf fil<Hdg} F^qH^i_{\inf}(X/\C)\hookrightarrow F^qH^i(X^{\an},\C).\end{equation}  for all $q,i\ge0$,
		In fact, Du Bois  \cite[3.18]{du81complexe} introduces the Deligne-Du Bois complex $\underline{\Omega}_{X/\C}^{\bullet}$  of $X$, which is a filtered complex. 
		By \cite[Thm.~4.5]{du81complexe}, there is a natural isomorphism $H^i(X,\underline{\Omega}_{X/\C}^{\bullet})\cong H^i(X^{\an},\C)$ for every $i\ge0$, and because $X$ is \emph{proper} over $\C$, the spectral sequence \[E_1^{p,q}=H^q(X,\underline{\Omega}_{X/\C}^p)\Rightarrow H^{p+q}(X^{\an},\C)\] degenerates at $E_1$ and abuts to the Hodge filtration on  $H^n(X^{\an},\C)$. By \cite[Sec.~4.1]{du81complexe}, there is a canonical morphism of filtered complexes $\rho:\Omega_{X/\C}^{\bullet}\to \underline{\Omega}_{X/\C}^{\bullet}$ inducing a commutative square\begin{center}
		\begin{tikzcd}
			H^i_{\inf}(X/\C) \arrow[d, hook, "\iota"] \arrow[r, equal] & {H^i(X^{\an},\C)} \arrow[d, equal]             \\
			H_{\dR}^i(X/\C) \arrow[r, "{H^i(X,\rho)}"]          & {H^i(X,\underline{\Omega}_X^{\bullet}).}
		\end{tikzcd}
		\end{center}Together with Corollary \ref{cor:inf fil Hodge fil}, this square implies \eqref{inf fil<Hdg}.
		 
		 \item The inclusion \eqref{inf fil<Hdg} can be strict. In fact, by properness of $X$ and GAGA, $F^qH^i_{\dR}(X/\C)\to F^qH^i_{\dR}(X^{\an})$ is an isomorphism. Whence, the commutative square \begin{center}
		\begin{tikzcd}
			H^i_{\inf}(X/\C) \arrow[d] \arrow[r, equal] & {H^i(X^{\an},\C)} \arrow[d, hook] \\
			H^i_{\dR}(X/\C) \arrow[r, "\cong"]   & H^i_{\dR}(X^{\an})               
		\end{tikzcd} 
		\end{center}gives rise to a diagram  \begin{center}
	\begin{tikzcd}
		F^qH^i_{\inf}(X/\C) \arrow[d] \arrow[r, hook] & {F^qH^i(X^{\an},\C)}  \\
		F^qH^i_{\dR}(X/\C) \arrow[r, "\cong"]         & F^qH^i_{\dR}(X^{\an}).
	\end{tikzcd}
	\end{center}From \cite[Example 4.5]{arapura11kahler}, there is a projective curve $X$ over $\C$ such that  $H^1(X^{\an},\C)\to H^1_{\dR}(X^{\an})$  does not send $F^1H^1(X^{\an},\C)$ inside $F^1H^1_{\dR}(X^{\an})$.	For this curve, \eqref{inf fil<Hdg} with $q=i=1$ is a strict subspace. See  \cite[p.39]{barbieri94neron} for a \emph{normal} projective surface $X$ such that  \eqref{inf fil<Hdg} with $q=1$ and $i=2$ is a strict subspace.\end{enumerate}
\end{rk}

	\subsection*{Acknowledgments}I express sincere gratitude to my mentor Emiliano Ambrosi for many helpful discussions and insights.
I thank Xinyu Shao and Yicheng Zhou heartily for answering my numerous questions on crystalline cohomology. I am grateful to Luisa Fiorot and Mauro Porta for answering my questions on their work. Remark \ref{inf fil vs Hdg fil} \ref{smooth inf Hdg} is learned from Junhui Qin. I am indebted to Zhouhang Mao for discussions on Theorem \ref{thm:Gro conj}. I thank Hui Zhang for his help. \subsection*{AI Declaration}The initial proofs in Section \ref{sec:GMconnection} and the revision of the whole manuscript were assisted by the \href{https://github.com/frenzymath/Rethlas}{Rethlas agent} using the \texttt{gpt-6.2-astra} model.
	\printbibliography
\end{document}